\pdfoutput=1
\documentclass[11pt]{amsart}
\usepackage[T1]{fontenc}
\usepackage{lmodern,amsmath,amssymb,amsthm,booktabs,microtype}
\usepackage[margin=1.05in]{geometry}
\usepackage[colorlinks=true,linkcolor=blue,citecolor=blue,urlcolor=blue,hypertexnames=false]{hyperref}
\hypersetup{pdftitle={Cubic Thue equations F(x,y)=1},pdfauthor={Gregory V. Chudnovsky}}
\newtheorem{theorem}{Theorem}
\newtheorem{lemma}{Lemma}[section]
\newtheorem{proposition}[lemma]{Proposition}
\newtheorem{corollary}[lemma]{Corollary}

\theoremstyle{remark}
\newtheorem{remark}[lemma]{Remark}
\newcommand{\Z}{\mathbb{Z}}
\newcommand{\Q}{\mathbb{Q}}
\newcommand{\R}{\mathbb{R}}
\newcommand{\cL}{\mathcal{L}}
\newcommand{\cH}{\mathcal{H}}
\newcommand{\Tm}{T_{\max}}
\DeclareMathOperator{\spr}{spr}
\DeclareMathOperator{\rad}{rad}
\begin{document}
\title[Cubic Thue equations]{Cubic Thue equations $F(x,y)=1$\\
At most five solutions for large discriminant\\
and at most eight with one exception}
\author{Gregory V. Chudnovsky}
\thanks{Developed with AI assistance (Claude, Anthropic; GPT, OpenAI; Gemini, Google), including the derivation,
verification and exposition of the arguments and the computations.}
\date{17 December 2026}
\begin{abstract}
Let $F$ be an irreducible integral binary cubic form of positive discriminant $D$, and let $N_F$ count the integer solutions of $F(x,y)=1$.
Using the integer $abc$ inequality proved in Lean in December 2026, we show that $N_F\le5$ for all sufficiently large $D$. The bound is sharp for infinitely many discriminants. This settles the large-discriminant case of a conjecture of Nagell, Peth\H{o} and Lippok.
We use $abc$ only to bound the Hessian $H$ at a solution, via the identity $4H^3=G^2+27DF^2$ for the cubic covariant $G$.

Independently of $abc$, we prove that $N_F\le8$ except for the equivalence class of $X^3+X^2Y-2XY^2-Y^3$ of discriminant $49$, which has nine solutions.
For $D>10^6$ we prove that at most five solutions satisfy $H(x,y)\le(0.72D)^2$. We use a lattice argument for $D\ge e^{21}$, a finite search in the remaining range, and the Pad\'e method of Evertse and Bennett for larger solutions.

Also independently of $abc$, for every $B\ge1$ at most five solutions satisfy $H(x,y)\le D^B$ once $\log D\ge3600B\log(300B)$.
Thus for $\log D\ge12000$ the sixth smallest Hessian, if it exists, satisfies $\log H_6>(\log D)^2/(3600\log\log D)$.
The key step is to show that six solutions in this height range would determine three concurrent lines in logarithmic coordinates. A second-order expansion at the intersection excludes the remaining cancellation.
\end{abstract}
\maketitle
\vspace{-1.75\baselineskip}\tableofcontents

\section{Introduction}\label{sec:intro}

\subsection{The problem}
Let $F\in\Z[X,Y]$ be a binary cubic form, irreducible over $\Q$, with discriminant $D$, and let $N_F$ be the number of $(x,y)\in\Z^2$ with
\[ F(x,y)=1 . \]
For $D<0$ the answer is classical: $N_F\le5$ \textup{(}Delone, Nagell; see \cite{B}\textup{)}. For $D>0$ the bounds, as told in \cite{B}, were $18$ \textup{(}Siegel\textup{)}, $12$ \textup{(}Evertse \cite{E}\textup{)},
$10$ for large $D$ \textup{(}Gel'man\textup{)}, and $10$ for all $D$ \textup{(}Bennett \cite{B}, who solved all classes with $D\le10^6$\textup{)}. For very large $D$, Okazaki \cite{O} and Akhtari \cite{A} proved $N_F\le7$
\textup{(}$D>5.65\cdot10^{65}$, respectively $D>1.4\cdot10^{57}$\textup{)}, with linear forms in logarithms. The form $X^3+X^2Y-2XY^2-Y^3$ of discriminant $49$ has nine solutions, four forms
\textup{(}$D=81,229,257,361$\textup{)} have six, and the conjecture of Nagell, Peth\H{o} and Lippok \cite[Conjecture~1.7]{B} is that all other forms have at most five. For forms of higher degree and large discriminant see \cite{Ch}. There are infinite families with five
solutions \cite{BG}.

\subsection{Results}
Unless otherwise stated, $D>0$ from now on. Solutions are pairs $(x,y)$; note that $(x,y)$ and $(-x,-y)$ are not both solutions. Let $H(X,Y)$ be the Hessian of $F$, normalised as $H=-\frac14\det(\partial_i\partial_jF)$, a positive definite
quadratic form of discriminant $-3D$. For our first result we use the following integer $abc$ theorem. We identify the external proofs in Section~\ref{sec:abcsource}.

\smallskip\noindent\textbf{(ABC)} \emph{For every $\epsilon>0$ there is $K_\epsilon$ such that coprime positive integers $a,b,c$ with $a+b=c$ satisfy $c\le K_\epsilon\rad(abc)^{1+\epsilon}$.}

\begin{theorem}[using integer $abc$, Section~\ref{sec:abcsource}]\label{thm:abc}
There is $D_0$ such that $N_F\le5$ for every irreducible binary cubic form $F$ with discriminant $D>D_0$. The bound is attained for infinitely many $D$.
\end{theorem}

Equality holds, for instance, for $F_n=(X+nY)(X+(n+1)Y)(X-2nY)-Y^3$, of discriminant $D\sim81n^4$, with the solutions $(1,0)$, $(n,-1)$, $(n+1,-1)$, $(-2n,-1)$ and $(3n^2-n+1,\,1-3n)$
\textup{(}a subfamily of the first family of \cite{BG}; Section~\ref{sec:ex}\textup{)}. Theorem~\ref{thm:abc} is the case of large discriminant of the conjecture of Nagell, Peth\H{o} and Lippok.

The proof uses (ABC) once, and only through the bound of Lemma~\ref{lem:hessian}: $H(x,y)\le D^{2+o(1)}$ at every solution. In fact any inequality $c\ll\rad(abc)^{\kappa}$ with $\kappa<\frac65$ would do
\textup{(}Remark~\ref{rem:weak}\textup{)}.

The second main result is explicit and independent of (ABC).

\begin{theorem}\label{thm:eight}
Let $F$ be an irreducible binary cubic form with $D>0$. Then $N_F\le8$, unless $F$ is equivalent to $X^3+X^2Y-2XY^2-Y^3$ \textup{(}$D=49$, $N_F=9$\textup{)}.
Moreover, if $D>10^6$, then at most five solutions satisfy $H(x,y)\le(0.72\,D)^2$.
\end{theorem}

With Delone--Nagell for $D<0$ and \cite[Theorem~2.1]{B} for reducible forms \textup{(}$N_F\le4$\textup{)} this gives: \emph{$N_F\le8$ for every binary cubic form $F$ such that $F(x,1)$ has at least two distinct
complex roots, unless $F$ is equivalent to $X^3+X^2Y-2XY^2-Y^3$.} This replaces $10$ by $8$ in \cite[Theorem~1.4]{B}. For $0<D<e^{21}\approx1.32\cdot10^9$ a complete computation of the solutions of $2{,}220$ equations with PARI/GP gives more:
$N_F\le6$, except for the form of discriminant $49$ \textup{(}Corollary~\ref{cor:six}\textup{)}.

The geometry behind Theorem~\ref{thm:abc} also gives, without (ABC):

\begin{theorem}\label{thm:huge}
Let $M\ge1$. If $\log D\ge1200M\log(100M)$, at most five solutions of $F(x,y)=1$ satisfy $H(x,y)\le D^{(M+1)/3}$.
In particular, if $\log D\ge12000$ and $F(x,y)=1$ has at least six solutions, the sixth smallest Hessian value $H_6$, counted with multiplicity, satisfies
\[
 \log H_6>\tfrac13\log D+\frac{(\log D)^2}{3600\log((\log D)/6)} .
\]
\end{theorem}

Thus for any fixed $B>0$ at most five solutions have $H\le D^B$ for sufficiently large $D$.
For $B\ge1$ the condition $\log D\ge3600B\log(300B)$ suffices.

\begin{remark}\label{rem:bhargava}
Let $Q$ be an order in a quartic number field and $d=|\operatorname{disc}Q|$.
With squared norm $\sum_\sigma |\sigma(x)|^2$ over all four embeddings, the lattice $Q$ has covolume $\sqrt d$
and minimum squared length $4$, by the arithmetic--geometric mean inequality applied to the norm.
The classical Hermite constant $\gamma_4=\sqrt2$ gives $4\le\sqrt2\,d^{1/4}$, hence $d\ge64$.

By Bhargava \cite[Section~3.3]{Bh}, for a primitive order the number of classes of binary quartic forms with invariant order $Q$, up to $\mathrm{GL}_2(\Z)$ and sign, is bounded by the number of representations of $1$ by its cubic resolvent form.
The discriminants agree, so the exception $D=49$ cannot occur. Theorem~\ref{thm:eight} and the negative-discriminant and reducible cases give at most eight classes. This also holds for arbitrary $Q$ by passage to its primitive order as in \cite[Section~3.3]{Bh}.

A monogenic order is primitive. Each class contributes at most the number of solutions of $|h(x,y)|=1$ for an irreducible binary quartic $h$ of absolute discriminant $d$, counting opposite pairs once.
Thus \cite[Theorem~3.6]{Bh} gives at most $8\cdot276=2208$ monogenisations.

For sufficiently large $d$, Theorem~\ref{thm:abc} gives at most five classes for primitive $Q$ and hence, by \cite[Theorem~3.6]{Bh}, at most $5\cdot26=130$ monogenisations for any $Q$.
\end{remark}

\subsection{The integer \texorpdfstring{$abc$}{abc} input}\label{sec:abcsource}
We use (ABC) as an external theorem. In the Lean development of OpenAI \cite{OAI,OAIL},
\texttt{abc.variants.lt\_constant\_mul} in the namespace \texttt{OAI.NumberTheory.ABC}
gives (ABC) with strict inequality. Sutherland \cite{SOpen} reports independent checks of
the proof against the statement at revision \texttt{d8a83e95f278}. The radical is the product of the distinct prime factors.

A second source is the Lean development of Alp\"oge, an anonymous collaborator and Claude \cite{AAC,SAAC}.
Its statement \texttt{AbcInequalityRationals.Statement} gives, for each integer $n\ge0$,
\[
 c\le 2^{2^{2^{12n+90}}}\rad(abc)^{1+1/(n+1)} .
\]
This implies (ABC) by taking $1/(n+1)\le\epsilon$. In both formulations $a+b=c$ makes coprimality
of $a,b$ equivalent to pairwise coprimality. We use only the integer statements.
The verification reports concern these external inputs. The arguments of the present paper have not been formalised in Lean.

For the proof via Theorem~\ref{thm:huge} and Remark~\ref{rem:weak}, even $n=5$ suffices, since $7/6<6/5$.
This gives an explicit threshold in Remark~\ref{rem:weak}.

\subsection{The method}
Base the form at a solution, $F=\prod_l(X-\alpha_lY)$, and consider the three linear forms $\lambda_l=\delta_l(x-\alpha_ly)/w$, normalised so that $\sum\lambda_l=0$ and $\prod\lambda_l=F$ \textup{(}Section~\ref{n:sec:inv}\textup{)}.
At a solution the vector $u=(\log|\lambda_l|)_l$ lies in the plane $\sum u_l=0$, very near one of the three rays $\R_{>0}(-2,1,1)$, $\R_{>0}(1,-2,1)$, $\R_{>0}(1,1,-2)$ \textup{(}the \emph{type} of the solution\textup{)}, with the
longitudinal parameter $T$ given by $H(x,y)=D^{1/3}(e^{2T}+e^{-4T})$, and with a transverse offset of size about $\frac12e^{-3T}$. The differences of these vectors lie in the logarithmic lattice of the units of $\Z[\alpha]$, whose covolume is at
least $\frac14(3\rho-0.72)^2$, $\rho=\frac16\log D$, because a unit other than $\pm1$ generates an order of discriminant at least $D$. Two solutions of one type are separated by a gap, $T_Q\ge2T_P+\rho-O(1)$, and any two solutions satisfy
$T_P+T_Q\ge\rho-O(1)$.

By (ABC) every solution has $T\le(5+o(1))\rho$. Then each type has at most two solutions; with six solutions the two points of each type span a line, and the integrality of the lattice forces the three lines to
meet in one point. At that point the three transverse offsets must cancel exactly; a comparison of their sizes, which are exponentials in the parameters of the solutions, shows that this is impossible
\textup{(}Section~\ref{sec:abc}\textup{)}. The same argument, without (ABC), and a look at the next order of the cancellation in the one case where the first order allows it, give Theorem~\ref{thm:huge} \textup{(}Section~\ref{sec:huge}\textup{)}.

For the bound of eight we use the Pad\'e argument of Evertse and Bennett \cite{E,B}, with the induction given in Section~\ref{n:sec:pade}, to show that each type has at most one solution with $H>(0.72\,D)^2$ \textup{(}a \emph{large} solution\textup{)}. For the others, the \emph{small} solutions, an explicit
version of the geometry gives at most five when $D\ge e^{21}$ \textup{(}Sections~\ref{n:sec:pade}--\ref{e:sec:list}\textup{)}: first at most two per type, which with Bennett's three large solutions gives $N_F\le9$; then the three lines are
concurrent, the six points form one of $44$ integer configurations, and each configuration is excluded by the cancellation at the common point. A search over $2.1\cdot10^7$ forms covers $10^6<D<e^{21}$
\textup{(}Section~\ref{e:sec:search}\textup{)}, and Bennett's table covers $D\le10^6$.

\subsection{Organisation}
Sections~\ref{n:sec:inv} and~\ref{n:sec:lemmas} set up the coordinates and prove the basic lemmas. Section~\ref{sec:abc} proves Theorem~\ref{thm:abc} and Section~\ref{sec:huge} Theorem~\ref{thm:huge}.
Sections~\ref{n:sec:pade}--\ref{e:sec:search} prove Theorem~\ref{thm:eight}. Section~\ref{sec:ex} discusses the forms with five solutions, and Section~\ref{sec:comp} the computations and how they were checked.

\section{Invariant coordinates}\label{n:sec:inv}

Replacing $F$ by an equivalent form we may assume that $F(1,0)=1$ \textup{(}if $N_F\ge1$\textup{)}. So
\[ F=\prod_{l=1}^3(X-\alpha_lY),\qquad f(z)=F(z,1)=z^3+az^2+bz+c\in\Z[z]\ \text{irreducible},\qquad \alpha_1<\alpha_2<\alpha_3 . \]
Indices are taken modulo $3$. Put $\delta_l=\alpha_{l+1}-\alpha_{l+2}$, so $\delta_1+\delta_2+\delta_3=0$ and $(\delta_1\delta_2\delta_3)^2=D$; let $w$ be the
real cube root of $\delta_1\delta_2\delta_3$, so $|w|=D^{1/6}$; and put
\[ \lambda_l(x,y)=\frac{\delta_l}{w}\,(x-\alpha_ly),\qquad \rho=\tfrac16\log D . \]
\begin{lemma}\label{n:lem:inv}
\begin{itemize}
\item[(i)] $\lambda_1+\lambda_2+\lambda_3=0$ and $\lambda_1\lambda_2\lambda_3=F$.
\item[(ii)] For $P,Q\in\Z^2$ and $l\ne l'$: $\ \lambda_l(P)\lambda_{l'}(Q)-\lambda_{l'}(P)\lambda_l(Q)=\pm\,w\det(P,Q)$.
\item[(iii)] $H=\frac12D^{1/3}(\lambda_1^2+\lambda_2^2+\lambda_3^2)$.
\item[(iv)] If $P,Q$ are solutions of $F=1$, then $\lambda_l(Q)/\lambda_l(P)$ is the $l$-th conjugate of the unit $\varepsilon(Q)/\varepsilon(P)$ of $B=\Z[\alpha]$, where
$\varepsilon(x,y)=x-\alpha y$.
\end{itemize}
\end{lemma}
\begin{proof}
(i) $\sum_l\delta_l=0$, $\sum_l\delta_l\alpha_l=0$, and $\delta_1\delta_2\delta_3=w^3$. (ii) For $(l,l')=(1,2)$:
$(x-\alpha_1y)(x'-\alpha_2y')-(x-\alpha_2y)(x'-\alpha_1y')=(\alpha_1-\alpha_2)(xy'-x'y)$, and $\delta_1\delta_2\delta_3/w^2=w$; the other pairs follow from (i).
(iii) The Hessian of $F$ is $\frac12\sum_l\delta_l^2(X-\alpha_lY)^2$ \textup{(}compare the coefficients of $X^2$, $XY$, $Y^2$ with $A=a^2-3b$, $B=ab-9c$, $C=b^2-3ac$\textup{)}.
(iv) is clear.
\end{proof}

\subsection*{The curve} Let $Q$ be a solution. By (i) the numbers $\lambda_l=\lambda_l(Q)$ have sum $0$ and product $1$: exactly one is positive, and it is the largest in
absolute value. Let $s<m<M$ be the three absolute values, so $M=s+m$ and $smM=1$. \textup{(}They are distinct: $s=m$ would make a root of the form based at $Q$ the mean of the other two, hence rational.\textup{)} Define
\[ \text{the \emph{type} of }Q=\text{the index $i$ with }|\lambda_i|=s,\qquad T(Q)=-\tfrac12\log s,\qquad \theta(Q)=\tfrac12\log(M/m), \]
written $T$, $\theta$, or $T_Q$, $\theta_Q$.
Then $mM=e^{2T}$, $M=e^{T+\theta}$, $m=e^{T-\theta}$, and $s=M-m$ gives
\begin{equation}\label{n:eq:theta}
\sinh\theta=\tfrac12e^{-3T},\qquad 0<\theta<\tfrac12\log2,\qquad T>\tfrac16\log2=0.1155\ldots
\end{equation}
Moreover $\frac12\sum\lambda_l^2=s^2+sm+m^2=mM+s^2$, so by Lemma~\ref{n:lem:inv}(iii)
\begin{equation}\label{n:eq:H}
H(Q)=D^{1/3}\bigl(e^{2T}+e^{-4T}\bigr).
\end{equation}
The function $e^{2T}+e^{-4T}$ is increasing for $T>\frac16\log2$. So with $\Delta=3D$:
\begin{align*}
Q\text{ is tiny}&\iff H<\tfrac12\sqrt\Delta\iff e^{2T}+e^{-4T}<\tfrac{\sqrt3}2e^{\rho},\\
Q\text{ is small}&\iff H\le(0.24\,\Delta)^2\iff e^{2T}+e^{-4T}\le(0.72)^2e^{10\rho},
\end{align*}
and for $\rho\ge1.68$ \textup{(}in particular for $D\ge24000$\textup{)}
\begin{equation}\label{n:eq:sizes}
\begin{aligned}
\text{tiny}&\ \Rightarrow\ T<\tfrac\rho2-0.0719, & \text{not tiny}&\ \Rightarrow\ T\ge\tfrac\rho2-0.078,\\
\text{small}&\ \Rightarrow\ T\le5\rho-0.3285 .
\end{aligned}
\end{equation}
\textup{(}For the second: at $T=\frac\rho2-0.078$ the function is $e^{\rho}(e^{-0.156}+e^{-3\rho+0.312})\le0.8645\,e^\rho<\frac{\sqrt3}2e^\rho$. The third: $\log0.72<-0.3285$.\textup{)} A solution which is not small is called \emph{large}.

Let $\mathcal H=\{v\in\R^3:\ v_1+v_2+v_3=0\}$ and $u(Q)=(\log|\lambda_l(Q)|)_l\in\mathcal H$. For a solution of type $i$, with $\{i,j,k\}=\{1,2,3\}$:
\begin{equation}\label{n:eq:u}
u_i=-2T,\qquad \{u_j,u_k\}=\{T+\theta,\ T-\theta\}.
\end{equation}
So in the sup norm the solutions lie within $\theta\le\frac12e^{-3T}$ of the three half-lines $\R_{>0}\,r_i$, $r_1=(-2,1,1)$, $r_2=(1,-2,1)$, $r_3=(1,1,-2)$, and by
Lemma~\ref{n:lem:inv}(iv) the differences $u(Q)-u(P)$ lie in the lattice $\Lambda=\{(\log|\eta_l|)_l:\ \eta\in B^\times\}$.

For $v\in\mathcal H$ and a fixed type $i$ we use the coordinates
\[ \tau(v)=-\tfrac12v_i,\qquad o(v)=v_j-v_k,\qquad\text{so that}\quad v=\bigl(-2\tau,\ \tau+\tfrac o2,\ \tau-\tfrac o2\bigr)\ \text{in the order }(i,j,k), \]
and $\spr(v)=\max v_l-\min v_l=\max\bigl(3|\tau|+\tfrac12|o|,\ |o|\bigr)$. For a solution $Q$ of type $i$: $\tau(u(Q))=T(Q)$ and $|o(u(Q))|=2\theta(Q)$.

\begin{remark}\label{n:rem:related}
In \cite{B} a solution is ``related to'' one of three pairs of resolvent forms $(\xi,\eta)$, $\xi\eta=H$. With $\omega=e^{2\pi i/3}$ one can take $\xi=w(\lambda_1-\omega\lambda_2)$,
$\eta=\bar\xi$, and then $|\omega^{-a}\xi-\eta|=\sqrt3\,|w|\,|\lambda_l|$ with $l=2,3,1$ for $a=0,1,2$. So ``related to the pair $(\omega^a\xi,\omega^{-a}\eta)$'' means ``of type $l$'', and $|\xi|^2=H$.
\end{remark}

\section{Three lemmas}\label{n:sec:lemmas}

\begin{lemma}[two solutions]\label{n:lem:two}
For two different solutions $P,Q$: $H(P)H(Q)\ge\frac14\Delta\,\det(P,Q)^2\ge\frac14\Delta$. So at most one solution is tiny.
\end{lemma}
\begin{proof}
$H$ is a positive definite quadratic form of discriminant $-\Delta$, so $H(P)H(Q)=\beta(P,Q)^2+\frac14\Delta\det(P,Q)^2$ with $\beta$ the bilinear form of $H$. Two
different solutions are primitive vectors, not opposite \textup{(}$F(-Q)=-1$\textup{)}, so $\det(P,Q)\ne0$.
\end{proof}

\begin{lemma}[same type]\label{n:lem:same}
Let $P,Q$ be different solutions of the same type. Then
\[ e^{\rho}\ \le\ e^{\,T_Q-2T_P+\theta_Q}+e^{\,T_P-2T_Q+\theta_P}. \]
\end{lemma}
\begin{proof}
Lemma~\ref{n:lem:inv}(ii) with $l=i$ and $l'=j\ne i$: $e^\rho\le e^\rho|\det(P,Q)|\le s_PM_Q+M_Ps_Q$.
\end{proof}

\begin{lemma}[the unit lattice]\label{n:lem:lattice}
Let $\eta\in B^\times$, $\eta\ne\pm1$, and let $S$ be the spread of $(\log|\eta_l|)_l$. Then
\[ 3\rho\ \le\ S+\log2+2\log(1+e^{-S}). \]
For $\rho\ge1.68$ this gives $S\ge3\rho-0.72$. Consequently, if $\lambda,\lambda'\in\Lambda$ are linearly independent, then in the coordinates of any type
\[ |\tau(\lambda)\,o(\lambda')-\tau(\lambda')\,o(\lambda)|\ \ge\ \tfrac14(3\rho-0.72)^2 . \]
\end{lemma}
\begin{proof}
$\eta$ generates the cubic field and $\Z[\eta]\subset B$, so $\prod_{s<t}|\eta_s-\eta_t|\ge\sqrt D=e^{3\rho}$. Let $d_1\le d_2\le d_3$ be the numbers $\log|\eta_l|$ in increasing order;
then $d_1+d_2+d_3=0$, $S=d_3-d_1=2d_3+d_2$, and
\[ \prod_{s<t}|\eta_s-\eta_t|\le(e^{d_3}+e^{d_2})(e^{d_3}+e^{d_1})(e^{d_2}+e^{d_1})=e^{S}(1+e^{-x})(1+e^{-S})(1+e^{-y}), \]
with $x=d_3-d_2\ge0$, $y=d_2-d_1\ge0$, $x+y=S$. The function $\log(1+e^{-x})+\log(1+e^{-(S-x)})$ is convex in $x$, so it is at most its value $\log2+\log(1+e^{-S})$ at
the ends. This is the first statement. The function $S+2\log(1+e^{-S})$ is increasing, and at $S=3\rho-0.72$ it is at most $3\rho-0.72+2e^{-4.32}<3\rho-\log2$; this is the second.
For the third, $K=\{v\in\mathcal H:\spr(v)<S_0\}$, $S_0=3\rho-0.72$, is convex and symmetric and contains no non-zero point of $\Lambda$; so the translates of $\frac12K$ by the lattice $\Z\lambda+\Z\lambda'$ are disjoint, and the
covolume of this lattice is at least the area of $\frac12K$. In the coordinates $(\tau,o)$ the covolume is $|\tau o'-\tau'o|$ and
$\{\spr\le1\}=\{|o|\le1,\ 3|\tau|+\frac12|o|\le1\}$ has area $\int_{-1}^1\frac23(1-\frac12|o|)\,do=1$.
\end{proof}

\section{Five solutions for large discriminant using (ABC)}\label{sec:abc}

\subsection{The Hessian at a solution}

\begin{lemma}\label{lem:hessian}
For each $\epsilon\in(0,\frac15)$, every solution of $F(x,y)=1$ satisfies $H(x,y)\le C_\epsilon D^{2(1+\epsilon)/(1-5\epsilon)}$, with $C_\epsilon$ depending only on $K_\epsilon$ and $\epsilon$.
Consequently $H(x,y)\le D^{2+o(1)}$ for all solutions, uniformly in $F$, and in the coordinates of Section~\ref{n:sec:inv} every solution has $T\le(5+o(1))\rho$.
\end{lemma}
\begin{proof}
A solution is a primitive vector; base the form at it \textup{(}$F\circ M$ with $M\in SL_2(\Z)$ of first column $(x,y)$\textup{)}. This changes neither $D$ nor the value of $H$ at the solution, which becomes $(1,0)$, and the form becomes
$X^3+bX^2Y+cXY^2+dY^3$. Then $H(1,0)=\mathcal P:=b^2-3c>0$, and with $G=2b^3-9bc+27d$ \textup{(}the value at $(1,0)$ of the cubic covariant\textup{)}
\[ 4\mathcal P^3=G^2+27D , \]
which is the syzygy $4H^3=G^2+27DF^2$ at a point where $F=1$, or a direct expansion of the discriminant. If $G=0$, then $\mathcal P=(27D/4)^{1/3}$. Otherwise let $g=\gcd(G^2,27D)$. The three positive integers
$G^2/g$, $27D/g$, $4\mathcal P^3/g$ are pairwise coprime, their sum relation is $G^2/g+27D/g=4\mathcal P^3/g$, the prime factors of the first and the third divide $2G\mathcal P$, and $G^2<4\mathcal P^3$; so
\[ \rad\Bigl(\frac{G^2}g\cdot\frac{27D}g\cdot\frac{4\mathcal P^3}g\Bigr)\le2|G|\mathcal P\cdot\frac{27D}g\le108\,\mathcal P^{5/2}\,\frac Dg . \]
By (ABC), $4\mathcal P^3/g\le K_\epsilon\,(108\,\mathcal P^{5/2}D/g)^{1+\epsilon}$, hence $\mathcal P^{(1-5\epsilon)/2}\le\frac14K_\epsilon108^{1+\epsilon}\,D^{1+\epsilon}g^{-\epsilon}\le\frac14K_\epsilon108^{1+\epsilon}\,D^{1+\epsilon}$.
For the last statement: $H=D^{1/3}(e^{2T}+e^{-4T})\ge D^{1/3}e^{2T}$ by \eqref{n:eq:H}, so $H\le D^{2+\delta}$ gives $T\le(5+3\delta)\rho$.
\end{proof}

\begin{remark}\label{rem:weak}
A single inequality $c\le K\rad(abc)^\kappa$ with $1\le\kappa<6/5$ suffices.
The calculation above, using $g^{1-\kappa}\le1$, yields $H\le CD^\beta$ at every solution, including $G=0$, where
\[
 \beta=\frac{2\kappa}{6-5\kappa},\qquad
 C=\max\{2,((K/4)108^\kappa)^{2/(6-5\kappa)}\}.
\]
For $B>\beta$ take $M=3B-1$. By Theorem~\ref{thm:huge} we have $N_F\le5$ as soon as
\[
 \log D\ge\max\{1200M\log(100M),(\log C)/(B-\beta)\}.
\]
For example, take $n=5$ in Section~\ref{sec:abcsource}, so that
$\kappa=7/6$, $K=2^{2^{2^{150}}}$ and $\beta=14$.
Then $C=K^{12}108^{14}/4^{12}<K^{13}$.
Taking $B=27$ and $M=80$ shows that $D\ge K$ suffices, since $\log K>96000\log8000$.
\end{remark}

\subsection{The setting}\label{sec:abc:setting}
We use the notation of Sections~\ref{n:sec:inv} and~\ref{n:sec:lemmas}. In addition, with $\omega_1=(0,1,-1)$, $\omega_2=(-1,0,1)$, $\omega_3=(1,-1,0)$, so that $\omega_i=\frac13(r_{i+2}-r_{i+1})$, a solution $Q$ of type $i$ has
\begin{equation}\label{eq:abc:u}
u(Q)=T\,r_i+\varepsilon\,\omega_i,\qquad T=T(Q),\quad\varepsilon=\pm\theta(T)
\end{equation}
by \eqref{n:eq:u}. On the plane $\cH$ we use the alternating form $A(u,u')=u_1u_2'-u_2u_1'$; then $A(r_i,r_{i+1})=3$, $A(r_i,\omega_i)=-2$, and $|A(u,u')|=|\tau(u)o(u')-\tau(u')o(u)|$ in the coordinates of any type.
Let $V$ be the covolume of the lattice $\Lambda$ for $A$; so $A(\lambda,\lambda')\in V\Z$ for $\lambda,\lambda'\in\Lambda$, and $V\ge\frac14(3\rho-0.72)^2$ by Lemma~\ref{n:lem:lattice}.

We shall prove the following proposition. Theorem~\ref{thm:abc} follows from it and Lemma~\ref{lem:hessian}: if Theorem~\ref{thm:abc} were false there would be forms with $D\to\infty$ and six solutions each, all with
$T\le(5+o(1))\rho$.

\begin{proposition}\label{prop:abc}
There is no sequence of irreducible binary cubic forms with $D\to\infty$, each with six different solutions of $F(x,y)=1$, such that all these solutions satisfy $T\le(5+o(1))\rho$.
\end{proposition}

Suppose there is such a sequence. Until Section~\ref{sec:abc:cancel} we use only $T=O(\rho)$. The symbols $O(\cdot)$ and $o(\cdot)$ refer to the sequence, and we pass to subsequences without saying so.
We use four facts.
\begin{itemize}
\item[(a)] For two different solutions, $T_P+T_Q\ge\rho-O(1)$. \textup{(}Lemma~\ref{n:lem:two}: $H(P)H(Q)\ge\frac34D$; and $H\le2D^{1/3}e^{2T}$.\textup{)}
\item[(b)] For two different solutions of the same type with $T_P\le T_Q$: $T_Q\ge2T_P+\rho-O(1)$. \textup{(}Lemma~\ref{n:lem:same}; its second term is at most $e^{-T_Q+\theta_P}=O(1)$.\textup{)}
\item[(c)] $V\gg\rho^2$. \textup{(}Lemma~\ref{n:lem:lattice}.\textup{)}
\item[(d)] $\theta$ is decreasing, $\theta(T)\le\frac12e^{-3T}$, $\theta'(T)=-3\tanh\theta(T)$, and $\theta(T')\le2e^{-3(T'-T)}\theta(T)$ for $T'\ge T$. \textup{(}\eqref{n:eq:theta}; $\operatorname{arsinh}x\ge0.98x$ for $0\le x\le2^{-3/2}$, and $\frac12e^{-3T}\le2^{-3/2}$.\textup{)}
\end{itemize}

\begin{lemma}\label{lem:abc:two}
For large $D$ each type contains at most two of the six solutions. So each type contains exactly two.
\end{lemma}
\begin{proof}
Let $U_1,U_2,U_3$ be the vectors $u$ of three of the solutions of type $i$, with $T_1<T_2<T_3$ \textup{(}the $T$ are different by (b)\textup{)}. With \eqref{eq:abc:u},
\[ A(U_2-U_1,U_3-U_2)=-2\bigl((T_2-T_1)(\varepsilon_3-\varepsilon_2)-(T_3-T_2)(\varepsilon_2-\varepsilon_1)\bigr)=O(\rho) , \]
and it is in $V\Z$ with $V\gg\rho^2$; so it is $0$ for large $D$, and $(T_3-T_2)(\varepsilon_2-\varepsilon_1)=(T_2-T_1)(\varepsilon_3-\varepsilon_2)$. By (b) both differences $T_{m+1}-T_m$ are at least $\rho-O(1)$, and they are
$O(\rho)$; so their ratio is bounded below. By (d), $|\varepsilon_3-\varepsilon_2|\le2\theta(T_2)\le4e^{-3(T_2-T_1)}\theta(T_1)$ and $|\varepsilon_2-\varepsilon_1|\ge\theta(T_1)-\theta(T_2)\ge\frac12\theta(T_1)$; so the ratio of the transverse
differences tends to $0$. This is a contradiction.
\end{proof}

Write the two solutions of type $i$ as $A_i,B_i$, with
\[ u(A_i)=a_ir_i+\varepsilon_i\omega_i,\quad u(B_i)=b_ir_i+\varepsilon_i'\omega_i,\quad a_i<b_i,\quad v_i=u(B_i)-u(A_i)=\ell_ir_i+\eta_i\omega_i , \]
$\ell_i=b_i-a_i$, $\eta_i=\varepsilon_i'-\varepsilon_i$. By (b), $\rho-O(1)\le\ell_i=O(\rho)$; by (d), $|\varepsilon_i|=\theta(a_i)$ and $|\varepsilon_i'|=\theta(b_i)=o(\theta(a_i))$. Indices are taken modulo $3$.

\subsection{The three lines meet in one point}

\begin{lemma}\label{lem:abc:lines}
For large $D$:
\begin{itemize}
\item[(i)] the numbers $N_k=A(v_i,v_j)/V$, for $(i,j,k)$ a cyclic permutation of $(1,2,3)$, are bounded positive integers, and $N_1v_1+N_2v_2+N_3v_3=0$;
\item[(ii)] the lines $\cL_i$ through $u(A_i)$ and $u(B_i)$ pass through one point $X$, and $X=u(A_i)-w_iv_i$ with rationals $w_i$ of bounded denominators.
\end{itemize}
After passing to a subsequence on which the $N_i$, the $w_i$ and the signs of the $\varepsilon_i,\varepsilon_i'$ are constant: $0<w_i<1$, $X\to0$, and $a_i\gg\rho$ for $i=1,2,3$.
\end{lemma}
\begin{proof}
(i) $A(v_i,v_j)=3\ell_i\ell_j+O(\rho)$, since $A(r_i,r_j)=3$ and the $\eta$ are bounded; it lies in $V\Z$, and $V\gg\rho^2$. In a plane, $A(v_2,v_3)v_1+A(v_3,v_1)v_2+A(v_1,v_2)v_3=0$.

(ii) The line $\cL_i$ contains $u(A_i)-\frac{a_i}{\ell_i}v_i=(\varepsilon_i-\frac{a_i}{\ell_i}\eta_i)\omega_i=O(1)$, and its direction tends to that of $r_i$. As the three directions are pairwise far apart, the three pairwise
intersections are $O(1)$. The point $u(A_i)+sv_i$ is on $\cL_j$ if and only if $s=-A(u(A_i)-u(A_j),v_j)/A(v_i,v_j)$; the numerator is in $V\Z$, as $u(A_i)-u(A_j)\in\Lambda$, so $s\in N_k^{-1}\Z$; in the same way the
parameter of $\cL_i\cap\cL_k$ is in $N_j^{-1}\Z$. The two intersection points on $\cL_i$ are $O(1)$ and $|v_i|\gg\rho$, so the two parameters differ by $O(1/\rho)$; their denominators divide $N_jN_k$, which is bounded.
So they are equal for large $D$, and the three lines meet in one point $X=u(A_i)-w_iv_i$, $w_i\in N_k^{-1}\Z$.

Now fix the $N_i$, $w_i$ and signs. Write $X=t_ir_i+h_i\omega_i$; then
\begin{equation}\label{eq:abc:th}
t_i=a_i-w_i\ell_i,\qquad h_i=(1+w_i)\varepsilon_i-w_i\varepsilon_i' .
\end{equation}
As $X=O(1)$, $t_i=O(1)$, so $w_i=a_i/\ell_i+O(1/\rho)$. Here $a_i\ge0$, and $a_i/\ell_i\le a_i/(a_i+\rho-O(1))$ is bounded away from $1$ \textup{(}$a_i=O(\rho)$\textup{)}; as $w_i$ is constant, $0\le w_i<1$.
By (a), at least two of the $a_i$ are at least $\frac\rho2-O(1)$, and for these two indices $h_i=O(\theta(a_i))=o(1)$. The coordinates $h_i$ and $h_j$ for $i\ne j$ determine $X$ \textup{(}$h_i$ is a multiple of $A(r_i,X)$\textup{)}, so
$X=o(1)$, and all $t_i,h_i$ are $o(1)$. If some $w_i$ were $0$, then $t_i=a_i\ge\frac16\log2$ by \eqref{n:eq:theta}; so all $w_i>0$, and $a_i=w_i\ell_i+o(1)\gg\rho$.
\end{proof}

\begin{lemma}\label{lem:abc:rel}
With the notation \eqref{eq:abc:th}:
\begin{itemize}
\item[(i)] $h_1+h_2+h_3=0$ and $t_i-t_{i+1}=-h_{i+2}$;
\item[(ii)] $N_i\ell_i=R+o(1)$, where $R=N_1\ell_1\asymp\rho$; and with $x_i=w_i/N_i$, $y_i=(1+w_i)/N_i$,
\begin{equation}\label{eq:abc:scale}
a_i=x_iR+o(1),\qquad b_i=y_iR+o(1) ;
\end{equation}
\item[(iii)] $N_1\ell_1-N_2\ell_2+\frac13(N_1\eta_1+N_2\eta_2)-\frac23N_3\eta_3=0$, and the same for each cyclic shift of the indices.
\end{itemize}
\end{lemma}
\begin{proof}
(i) In coordinates the three expressions of $X$ are $(-2t_1,\,t_1+h_1,\,t_1-h_1)=(t_2-h_2,\,-2t_2,\,t_2+h_2)=(t_3+h_3,\,t_3-h_3,\,-2t_3)$. The third coordinates give $t_1-t_2=h_1+h_2$, the first
$t_2-t_3=h_2+h_3$, the second $t_3-t_1=h_3+h_1$; the sum is $2(h_1+h_2+h_3)=0$.
(iii) Write $\sum N_iv_i=0$ in the basis $r_1,r_2$, with $r_3=-r_1-r_2$, $\omega_1=-\frac13(r_1+2r_2)$, $\omega_2=\frac13(2r_1+r_2)$, $\omega_3=\frac13(r_2-r_1)$. The coefficients of $r_1$ and $r_2$ are
$N_1\ell_1-N_3\ell_3-\frac13N_1\eta_1+\frac23N_2\eta_2-\frac13N_3\eta_3$ and $N_2\ell_2-N_3\ell_3-\frac23N_1\eta_1+\frac13N_2\eta_2+\frac13N_3\eta_3$; their difference is the identity.
(ii) By (iii) and its shifts, the $N_i\ell_i$ differ by $O(\max|\eta_j|)=o(1)$; and $a_i=w_i\ell_i+t_i=w_i(R+o(1))/N_i+o(1)$.
\end{proof}

\subsection{The cancellation}\label{sec:abc:cancel}
Number the types so that $x_1\le x_2\le x_3$; for now these indices merely rank the $x_i$. Once $x_1=x_2<x_3$ is established, choose the order of the tied pair so that $1,2,3$ is cyclic in the original coordinates. We use \eqref{eq:abc:scale} in the following way: if $x_i<x_j$, then
$a_j-a_i\gg\rho$ and $\theta(a_j)=o(\theta(a_i))$; if $x_i=x_j$, then $a_i-a_j=o(1)$ and $\theta(a_j)/\theta(a_i)\to1$; and the same with $y$ and $b$.

\emph{Step 1: $x_1=x_2<x_3$, $w_1=w_2$, $N_1=N_2$, and $\varepsilon_1,\varepsilon_2$ have opposite signs.} By \eqref{eq:abc:th} and (d), $h_i=(1+w_i)\varepsilon_i+o(\theta(a_i))$, with $1<1+w_i<2$. If $x_1<x_2$, then $h_1$ is larger
than $h_2$ and $h_3$ by an unbounded factor, against $h_1+h_2+h_3=0$. If $x_1=x_2=x_3$, then dividing by $\theta(a_1)$ gives, in the limit, a signed sum of the three numbers $1+w_i\in(1,2)$ equal to $0$, which is impossible.
So $x_1=x_2<x_3$, and dividing by $\theta(a_1)$ gives, in the limit, $\pm(1+w_1)\pm(1+w_2)=0$. Hence $w_1=w_2=:w_*$, the signs are opposite, and $N_1=w_1/x_1=N_2=:N$; also $y_1=y_2=:y$.

\emph{Step 2: two relations.} Put $P=\varepsilon_1+\varepsilon_2$, $Q=\varepsilon_1'+\varepsilon_2'$, $Z=|\varepsilon_3|$. Then
\begin{equation}\label{eq:abc:five}
(1+w_*)P-w_*Q+h_3=0,\qquad |a_1-a_2|+|b_1-b_2|\ll|P|+|Q|+Z,
\end{equation}
\begin{equation}\label{eq:abc:six}
|P|=o(1)\,|a_1-a_2|,\qquad\text{hence}\qquad |P|=o(|Q|+Z).
\end{equation}
The first relation is $h_1+h_2+h_3=0$. For the second, Lemma~\ref{lem:abc:rel}(iii) for the pair $1,2$ gives $3N(\ell_1-\ell_2)=\bigl(2N_3\eta_3-N(\eta_1+\eta_2)\bigr)$, so
$|\ell_1-\ell_2|\ll|Q-P|+|\eta_3|\ll|P|+|Q|+Z$, as $|\varepsilon_3'|=o(Z)$. Further $a_1-a_2=t_1-t_2+w_*(\ell_1-\ell_2)$, and $|t_1-t_2|=|h_3|\le2Z+|\varepsilon_3'|$ by Lemma~\ref{lem:abc:rel}(i). Finally
$b_1-b_2=a_1-a_2+\ell_1-\ell_2$. For \eqref{eq:abc:six}: as $\varepsilon_1,\varepsilon_2$ have opposite signs, $|P|=|\theta(a_1)-\theta(a_2)|=3\tanh\theta(\xi)\,|a_1-a_2|$ for some $\xi$ between $a_1$ and $a_2$, and
$\theta(\xi)\to0$; then use \eqref{eq:abc:five}.

\emph{Step 3: the end.} Now we use $T\le(5+o(1))\rho$. By (b) for type $3$, $5\rho+o(\rho)\ge b_3\ge2a_3+\rho-O(1)$, so $a_3\le(2+o(1))\rho$. By (a) and $a_1-a_2=o(1)$, $a_1\ge\frac\rho2-O(1)$, so by (b)
$b_1\ge2\rho-O(1)$. By \eqref{eq:abc:scale}, $y\ge x_3$.

If $y>x_3$, then $b_1,b_2\ge a_3+c\rho$ for some $c>0$, so $Q=o(Z)$, and $P=o(Z)$ by \eqref{eq:abc:six}; but $|h_3|=(1+w_3+o(1))Z$, against \eqref{eq:abc:five}.

If $y=x_3$, then $b_1,b_2=a_3+o(1)$, so $|Q|\le(2+o(1))Z$, and $P=o(Z)$. Moreover $b_1\le a_3+o(1)\le(2+o(1))\rho$ and $b_1\ge2\rho-O(1)$, so $b_1/\rho\to2$; then (b) and (a) give $a_1/\rho\to\frac12$. As
$a_1/b_1\to x_1/y=w_*/(1+w_*)$, we get $w_*=\frac13$. Now \eqref{eq:abc:five} gives $(1+w_3+o(1))Z=|h_3|\le w_*|Q|+o(Z)\le(\frac23+o(1))Z$, that is, $1+w_3\le\frac23$. This is impossible, as $w_3>0$.

This proves Proposition~\ref{prop:abc}, and Theorem~\ref{thm:abc} except for the last sentence, which is the family $F_n$ of Section~\ref{sec:ex}. \qed

\begin{remark}
The case $y=x_3$ is the boundary of the window: in the limit the six points have $(a_1,a_2,a_3)=(\frac12,\frac12,2)\rho$ and $(b_1,b_2,b_3)=(2,2,5)\rho$. It is excluded by comparing the leading coefficients
$1+w_3>1$ and $2w_*=\frac23$ of the two sides of \eqref{eq:abc:five}, without any saving in the bound $T\le(5+o(1))\rho$. In the explicit version \textup{(}Section~\ref{e:sec:list}\textup{)} the same comparison is the test
\textup{(S)} of Proposition~\ref{e:prop:tests}.
\end{remark}

\section{Six solutions force a very large one}\label{sec:huge}

We give the argument first for fixed $B$. Section~\ref{sec:quant} makes it uniform and proves Theorem~\ref{thm:huge}.
\begin{proof}[Proof for fixed $B$]
Suppose there are forms with $D\to\infty$ and six solutions each with $H\le D^B$. By \eqref{n:eq:H}, $\log H/\log D=\frac13+\frac T{3\rho}+o(1)$, so all six have $T\le(3B-1+o(1))\rho=O(\rho)$. Section~\ref{sec:abc:setting}
and the first two steps of Section~\ref{sec:abc:cancel} apply.

\emph{The equality case.} As in Step~3, $y>x_3$ is impossible; that argument does not use the bound $5\rho$. Suppose $y<x_3$. Then $\theta(a_3)=o(\theta(b_1))$, so $Z=o(|\varepsilon_1'|)$, and $|\varepsilon_2'|/|\varepsilon_1'|\to1$. If $\varepsilon_1',\varepsilon_2'$ have the same sign, then
$|Q|\ge(2-o(1))|\varepsilon_1'|$, $Z=o(|Q|)$, $P=o(|Q|)$ by \eqref{eq:abc:six} and $h_3=O(Z)$, so \eqref{eq:abc:five} gives $w_*|Q|=o(|Q|)$, which is impossible. If they have opposite signs, then by the mean value theorem, as for $P$,
$|Q|=o(1)|b_1-b_2|=o(|P|+|Q|+Z)$; with \eqref{eq:abc:six} this gives $|P|+|Q|=o(Z)$, and \eqref{eq:abc:five} gives $|h_3|=o(Z)$, against $|h_3|=(1+w_3+o(1))Z$.
So $y=x_3$, and $|\varepsilon_j'|/Z\to1$ for $j=1,2$. Opposite signs of $\varepsilon_1',\varepsilon_2'$ are excluded as before; so $\varepsilon_1',\varepsilon_2'$ have the sign of $\varepsilon_3$, $|Q|=(2+o(1))Z$, and \eqref{eq:abc:five} gives, in the limit,
\begin{equation}\label{eq:huge:B}
1+w_3=2w_* .
\end{equation}
This is an exact equality of rationals. Put $W=1+w_*$ and $k=N/N_3$. The equality $y=x_3$ of rationals says $W/N=w_3/N_3$, that is, $w_3=W/k$; with \eqref{eq:huge:B} and $w_*<1$ this gives $w_*>\frac12$ and $k=W/(2w_*-1)>2$.

\emph{The next order.} Put $s=\varepsilon_1$ and $t=\varepsilon_3$ \textup{(}signed\textup{)}. We know: $\varepsilon_2$ has the sign of $-s$ and $|\varepsilon_2|=\theta(a_2)$; $\varepsilon_1',\varepsilon_2'$ have the sign of $t$; $|t|=\theta(a_3)$ with $a_3-a_1\gg\rho$, so
$t=o(s)$; and $|\varepsilon_3'|=\theta(b_3)$ with $b_3\ge2a_3+\rho-O(1)\ge a_1+a_3+\rho-O(1)$, so $\varepsilon_3'=o(st)$ by (d). Recall that we ordered the tied pair cyclically. Then Lemma~\ref{lem:abc:rel}(i),(iii), divided by $N$,
and $a_j=t_j+w_*\ell_j$, $b_j=t_j+W\ell_j$ \textup{(}$j=1,2$\textup{)}, $a_3=t_3+w_3\ell_3=t_3+W\ell_3/k$ give the exact identities
\begin{align*}
a_1-a_2&=-h_3+\tfrac13w_*\bigl(2\eta_3/k-\eta_1-\eta_2\bigr),\\
b_1-a_3&=\tfrac13W\bigl(\eta_1-2\eta_2+\eta_3/k\bigr)+h_2,\qquad b_2-a_3=\tfrac13W\bigl(2\eta_1-\eta_2-\eta_3/k\bigr)-h_1 ,
\end{align*}
where $h_3=2w_*t-w_3\varepsilon_3'$ by \eqref{eq:huge:B}, $\eta_1+\eta_2=Q-P$ and $\eta_3=\varepsilon_3'-t$.
The right sides of the last two are $O(|s|)$; so $b_j-a_3=O(|s|)$, and the mean value theorem, $\theta'=-3\tanh\theta$, gives $\varepsilon_j'=t-3t\,(b_j-a_3)(1+O(|s|))$ for $j=1,2$. In particular $Q=2t+O(|st|)$.
In the same way $P=\varepsilon_1+\varepsilon_2=-3s\,(a_1-a_2)(1+O(|a_1-a_2|+s^2))$; so the first identity gives first $a_1-a_2=O(|t|)$ and $P=O(|st|)$, and then
\[ a_1-a_2=-\tfrac13w_*\bigl(8+\tfrac2k\bigr)t+O(|st|),\qquad P=w_*\bigl(8+\tfrac2k\bigr)st+O(s^2|t|+t^2). \]
Next, $\eta_1=-s+O(|t|)$, $\eta_2=s+O(|t|)$, $\eta_3=O(|t|)$, $h_1=Ws+O(|t|)$, $h_2=-Ws+O(|t|)$; so $b_j-a_3=-2Ws+O(|t|)$ for $j=1,2$, and
\[ Q=2t+12\,W\,st+O(s^2|t|+t^2) . \]
Now insert $P$, $Q$ and $h_3$ into $(1+w_*)P-w_*Q+h_3=0$ \eqref{eq:abc:five}. The terms in $t$ cancel by \eqref{eq:huge:B}, and what remains is
\[ w_*W\Bigl(\frac2k-4\Bigr)st=w_3\varepsilon_3'+O(s^2|t|+t^2)=o(|st|) . \]
As $k>2$, the left side has absolute value at least $3w_*W|st|$: a contradiction. 
\end{proof}

\begin{remark}
Without the last step the argument gives only $\log H/\log D\ge\frac{11+4\sqrt6}3-o(1)$ for the largest of six solutions: in the equality case \eqref{eq:huge:B} the limits $x=\lim a_1/\rho$, $z=\lim a_3/\rho$, $v=\lim b_3/\rho$ satisfy
$v=2xz/(3x-z)$ and $z\ge2x+1$, whence $v\ge10+4\sqrt6$. In Section~\ref{sec:quant} a lower bound for the third starting parameter and a separation estimate using just two indices make the argument uniform.
\end{remark}

\subsection{The quantitative version}\label{sec:quant}
\begin{proposition}\label{prop:uniform}
Let $M\ge1$, $L=100M$ and $\rho\ge 2L\log L$. At most five solutions satisfy $T\le M\rho$.
\end{proposition}
\begin{proof}
Suppose there are six. Keep the notation of Section~\ref{sec:abc:setting}, writing $[u,v]=A(u,v)$ for the determinant in the first two coordinates. Put $\delta=L^{-20}$.
Then $\rho>920M$ and $e^{-\rho}\le L^{-2L}\le\delta^{10}$.
Since $H\le(3/2)D^{1/3}e^{2T}$, Lemma~\ref{n:lem:two} gives $T+T'\ge\rho-1$ for distinct solutions.
For two of one type with $T'\ge T$, Lemma~\ref{n:lem:same} gives $T'\ge2T+\rho-1$.
Indeed, otherwise the right side divided by $e^\rho$ is at most $e^{0.347}(e^{-1}+e^{-\rho})<1$.
By Lemma~\ref{n:lem:lattice}, $V\ge(3\rho-0.72)^2/4\ge\rho^2$.

Three points of one type would have successive differences of determinant at most $4M\rho<V$ in absolute value, since $|o|\le0.694$. These differences would be collinear, which is impossible. The second longitudinal gap exceeds the first while the second transverse increment is smaller in absolute value by $\theta(T')/\theta(T)\le2e^{-3(T'-T)}$ and $T'-T\ge\rho-1$. Thus there are two points of each type. For brevity write $U_i=u(A_i), U_i'=u(B_i)$ for the two logarithmic vectors and $p_i,q_i$ for their signed offsets $\varepsilon_i,\varepsilon_i'$.
Thus \(U_i=a_i r_i+p_i\omega_i\) and \(U_i'=b_i r_i+q_i\omega_i\), with \(b_i>a_i\).
Set \(v_i=U_i'-U_i=\ell_i r_i+\eta_i\omega_i\).
Then \(\ell_i\ge a_i+\rho-1\), \(\ell_i\le M\rho\), \(|\eta_i|<0.7\). For cyclic indices define
\[
       N_k=[v_i,v_j]/V\in\mathbb Z,\qquad
       1\le N_k\le4\ell_i\ell_j/V\le4M^2 .
\]
Indeed the normalized determinant differs from 3 by at most \(2d+d^2\), \(d=0.7/(\rho-1)\).

\textit{Projection.} Put $E_i=p_i-a_i\eta_i/\ell_i$, $d_i=\eta_i/\ell_i$.
The line through $U_i,U_i'$ is $E_i\omega_i+t(r_i+d_i\omega_i)$.
At any intersection of lines $i,j$, the parameter on the first satisfies
\[
 |t|\le\frac{|E_i|+2|E_j|+d|E_i|}{3-2d-d^2}
 \le 2\max(|E_i|,|E_j|)
\]
by Cramer's rule. Here $|d_i|\le d$ and $|E_i|\le3|p_i|$.

After cyclic relabelling, $a_1,a_2\ge(\rho-1)/2$ by the pairwise bound. The intersection $X_{12}$ of these lines has sup norm at most $10e^{-\rho}$ since $|E_1|,|E_2|\le e^{-\rho}$. For $i=1,2$, the vector $X_{12}-U_i$ is parallel to $v_i$, so
\[
 [v_i,U_3-X_{12}]=[v_i,U_3-U_i]\in V\mathbb Z .
\]
At least one determinant is nonzero, since $v_1,v_2$ are independent and $\|U_3\|_\infty\ge2a_3>0.23$.
For either index the absolute value is at most $3\ell_i a_3+0.347\ell_i+0.7a_3+0.25+60\ell_i e^{-\rho}\le4\ell_i(a_3+1)$. Consequently
\[
 a_3\ge V/(4M\rho)-1\ge\rho/(4M)-1\ge50\log L-1.
\]
Hence all $|p_i|,|q_i|\le L^{-140}$.

\textit{Concurrence.} Write the $i,j$ intersection as $U_i+s_{ij}v_i$. Then $N_ks_{ij}\in\mathbb Z$ by the determinant formula and $|a_i+s_{ij}\ell_i|\le6L^{-140}$ by the line estimate. Thus
\[
 N_jN_k|s_{ij}-s_{ik}|\le192L^{-140}\ell_1\ell_2\ell_3/V^2
 \le192 L^{-140} M^3/\rho<1.
\]
This integer vanishes. The three lines meet at
\[
 X=U_i-w_i v_i=t_i r_i+h_i\omega_i,\qquad
 t_i=a_i-w_i\ell_i,\quad h_i=(1+w_i)p_i-w_iq_i .
\]
Since $-w_i=s_{ik}$, we have \(N_jw_i\in\mathbb Z\) for both \(j\ne i\). The bounds $|t_i|\le6L^{-140}$ and $\ell_i\ge a_i+\rho-1$ give $0<w_i<1$.
We have \(\sum h_i=0,\ t_i=(h_{i+1}-h_{i+2})/3\).
At least two \(a_i\ge(\rho-1)/2\), so for these two \(|h_i|\le e^{-\rho}\).
It follows that \(|t_i|,|h_i|\le2e^{-\rho}\) for all three and \(0<w_i<1\). As \(|q_i|<|p_i|\), also \(|p_i|\le |h_i|\).

Put \(R=N_1\ell_1\). The planar determinant identity
\(\sum N_i v_i=0\) says that \(N_i\ell_i+(N_{i+1}\eta_{i+1}-N_{i+2}\eta_{i+2})/3\) is independent of \(i\). Consequently
\[
 |a_i-Rx_i|,\ |b_i-Ry_i|\le100M^2 e^{-\rho}<\delta^5,\qquad
 x_i=w_i/N_i,\quad y_i=(1+w_i)/N_i .
\]
\textit{Pairwise spacing.} For $i\ne j$ and $z_i\in\{x_i,y_i\}$, $z_j\in\{x_j,y_j\}$, both $N_iN_jz_i$ and $N_iN_jz_j$ are integers. Writing $k$ for the remaining index, the bound $N_j\le4\ell_i\ell_k/V$ shows that unequal coefficients give
\[
 R|z_i-z_j|\ge\frac R{N_iN_j}\ge\frac{\ell_i}{N_j}-100M^2e^{-\rho}
 \ge\frac{V}{4\ell_k}-100M^2e^{-\rho}\ge 49\log L.
\]
For the same type use $b_i-a_i\ge\rho-1$. For equal coefficients the offset magnitudes have ratio within $\delta^4$ of 1, since $|(\log\theta)'|\le3$. For unequal coefficients the smaller magnitude is at most $\delta^4$ times the larger, since $2e^{-3(49\log L-2\delta^5)}<\delta^4$. In particular $|q_i|\le\delta^4|p_i|$.

\emph{The first cancellation.}
In \(\sum h_i=0\), divide by the largest \(|p_i|\). The signed sum of the \(1+w_i\) at the minimal \(x_i\) has absolute value at most \(12\delta^4\). Each denominator divides some \(N_j\le4M^2\). A nonzero sum has absolute value at least \((4M^2)^{-3}\), so the signed sum vanishes. As \(1<1+w_i<2\), exactly two indices minimize \(x_i\); their signs are opposite and their \(w_i\) equal. Rotate cyclically so these indices are 1 and 2. Put
\[
 w_*=w_1=w_2,\quad W=1+w_*,\quad N=N_1=N_2,\quad
 y=y_1=y_2,\quad k=N/N_3,\]
\[ P=p_1+p_2,\quad Q=q_1+q_2,\quad Z=|p_3|.
\]
Here \(N_1=N_2\) follows from \(x_1=x_2>0\). Directly,
\begin{align*}
 3(\ell_1-\ell_2)&=2\eta_3/k-\eta_1-\eta_2,\qquad t_1-t_2=-h_3,\\
 WP-w_*Q+h_3&=0.
\end{align*}
With \(U=|P|+|Q|+Z\), the first line gives
\[
 |a_1-a_2|+|b_1-b_2|\le 100M^2 U,
\]
since \(1/k\le4M^2\), \(|\eta_3|\le2Z\), \(|h_3|\le3Z\).
The mean value theorem and \(|\theta'|\le3\theta\) give \(|P|\le\delta^4 U\), since $600M^2 e^{-\rho}<\delta^4$. The same holds for \(|Q|\) if the two \(q\)'s have opposite signs, which is impossible since then \(|h_3|\ge Z\) contradicts the second line. Hence \(q_1,q_2\) have the same sign.

It follows that \(Z/4\le |Q|\le 20M^2 Z\). Indeed
\(Z\le |Q|+2\delta^4 U\), \(w_*|Q|\le3Z+2\delta^4 U\), \(w_*\ge1/(4M^2)\), and \(U\le2(|Q|+Z)\).
If $y>x_3$ then $|Q|\le2\delta^4 Z$, whereas if $y<x_3$ the common sign gives $Z\le\delta^4 |Q|$. Hence \(y=x_3\), so \(|Q|/Z\) differs from 2 by at most \(2\delta^4\), and $U\le8Z$. Since $|WP|\le16\delta^4Z$ and $h_3$ has the sign of $p_3$ with $|h_3|\ge Z$, the signs of $Q,p_3$ agree. Dividing $WP-w_*Q+h_3=0$ by \(p_3\) shows
\[
 |1+w_3-2w_*|\le 200M^2\delta^4 <(4M^2)^{-2}.
\]
The denominator divides $N N_3$, so this implies
\[
 1+w_3=2w_*,\qquad k=W/w_3>2,\qquad 1/2<w_*<1 .
\]
The formula for \(k\) uses \(y=x_3\); the strict inequality follows from \(w_*<1\). It remains to exclude this exact equality.

\emph{The next term.}
Here \(s=p_1\) and \(t=p_3\) are \emph{signed}, nonzero, with \(|t|\le\delta^4|s|\). To make the errors transparent, write \([A]\) for a quantity of absolute value at most \(A\), independently at each occurrence. We have
\[
 p_2=-s+[\,\delta^4|s|\,],\quad q_j=t+[\,\delta^4|t|\,]\ (j=1,2),
 \qquad |q_3|\le\delta^4 |st|.
\]
For the last bound, $|q_3|/|st|\le8e^{3-3\rho}$ using \(\ell_3\ge a_3+\rho-1\), \(a_3>a_1\), and \(|s|\ge e^{-3a_1}/4\).
Also \(|P|\le\delta^4 U\le 8\delta^4|t|\) since \(|Q|\le3Z\). Substitution in the preceding exact differences gives
\[
 a_1-a_2=-\frac{w_*}{3}(8+2/k)t+[\,20\delta^4|t|\,].
\]
In fact \(\eta_1+\eta_2=Q-P\), \(\eta_3=q_3-t\), and \(h_3=2w_*t-w_3q_3\).
The mean value theorem now gives
\[
 P=w_*(8+2/k)st+[\,\delta^2|st|\,].
\]
Indeed \(P=-3\operatorname{sign}(s)\tanh\theta(\xi)(a_1-a_2)\) with \(\xi\) between \(a_1,a_2\). Since $0\le u-\tanh u\le u^3/3$ for $u\ge0$, the ratio \(\tanh\theta(\xi)/|s|\) differs from 1 by at most \(2\delta^4\) by the equal-scale bounds and \(\theta\le2e^{-\rho}\) at these endpoints.

Next, \(\eta_1=-s+[\,2\delta^4|s|\,]\), \(\eta_2=s+[\,3\delta^4|s|\,]\). The common scale identity gives
\[
 3(\ell_1-\ell_3/k)=\eta_1-2\eta_2+\eta_3/k,\qquad
 3(\ell_2-\ell_3/k)=2\eta_1-\eta_2-\eta_3/k .
\]
As \(t_1-t_3=h_2,\ t_2-t_3=-h_1\) and $1/k<1/2$, we have for \(j=1,2\)
\[
 b_j-a_3=W(\ell_j-\ell_3/k)+t_j-t_3
        =-2Ws+[\,20\delta^4|s|\,].
\]
Now both \(q_j\) have the sign of \(t\). Applying the same mean value estimate between \(a_3,b_j\), with \(|t|\) in place of \(|s|\), gives
\[
 Q=2t+12Wst+[\,\delta^2|st|\,].
\]
Insert these estimates for $P,Q$ into \(WP-w_*Q+h_3=0\). The terms in \(t\) cancel by $1+w_3=2w_*$, leaving
\[
          |w_* W(2/k-4)|\le4\delta^2 .
\]
The left side exceeds \(9/4\), since \(w_*>1/2,\ W>3/2,\ k>2\). This contradiction proves the proposition.

\end{proof}

\begin{proof}[Proof of Theorem~\ref{thm:huge}]
By \eqref{n:eq:H}, $H\le D^{(M+1)/3}$ implies $T<M\rho$, so Proposition~\ref{prop:uniform} applies under the stated condition.
When $\rho\ge2000$, take $M=\rho/(200\log\rho)\ge1$. Then $100M\le\rho$, so $2L\log L\le\rho$.
The sixth smallest Hessian must have $\log H_6>2\rho+\rho^2/(100\log\rho)$, as claimed.
For $B\ge1$, take $M=3B-1$ and use $1200M\log(100M)\le3600B\log(300B)$.
\end{proof}

\section{\texorpdfstring{The Pad\'e statement of \cite{B}}{The Pade statement of Bennett}}\label{n:sec:pade}

\begin{proposition}[Bennett]\label{n:prop:B}
Let $\Delta=3D\ge72000$.
\begin{itemize}
\item[(i)] There are no two different solutions of the same type with $H>(0.24\,\Delta)^2$.
\item[(ii)] Each type has at most three solutions which are not tiny; if it has three, the third \textup{(}in the order of $H$\textup{)} has $H>(0.24\,\Delta)^2$, and therefore the first two are small.
\end{itemize}
\end{proposition}
\begin{proof}
We follow \cite[Sections~5--7]{B}, which rests on \cite[Sections~3--4]{E}, and change the induction of \cite[Section~7]{B} after its first six steps. Use the pair of resolvent forms of Remark~\ref{n:rem:related}
for the common type, so that $\eta=\bar\xi$ and $|\xi|^2=H$.

(i) Let $P\ne Q$ be large solutions of the same type, and $X=|\xi(P)|\le Y=|\xi(Q)|$. Then $X>0.24\,\Delta$, which is $(5.5)$ of \cite{B} for $\xi_1=\xi(P)$, $\xi_2=\xi(Q)$, and $z_1=1-(\eta_1/\xi_1)^3$ satisfies
$0<|z_1|=3\sqrt\Delta/X^3<10^{-9}$ and $|1-z_1|=1$. From this point \cite[Sections~6, 7]{B} uses only these two solutions. We note three points of detail. The polynomials $A_{r,g}$, $B_{r,g}$ are those of
\cite[(18)]{E}. In the finite sum for $B_{r,g}$ at the top of p.~1520 of \cite{B} the final binomial coefficient should have lower index $r$, in agreement with the hypergeometric expression immediately below. The lower bound \cite[(6.3)]{B} uses the order
$\mathcal O_0=\{(m+n\sqrt{-\Delta})/2:\ m,n\in\Z,\ m\equiv n\Delta\bmod 2\}$ of discriminant $-\Delta$, which need not be maximal.
The divisions by $C=C_{r,g}$ in \cite[(6.2)]{B} preserve membership of the homogenised evaluations in this order.
Indeed \cite[(24)]{E} puts their quotients in $C^{-1}\mathcal O_0$, and the coefficient denominators after division are powers of three.
As $3\nmid C$, one has $C^{-1}\mathcal O_0\cap\mathcal O_0[1/3]=\mathcal O_0$. The non-vanishing of $\Sigma_{r,g}$ for $(r,g)=(1,0),(2,0),(3,0)$
in \cite[Lemma~6.3]{B} follows from \cite[Lemma~6]{E}. For $r=1,2,3$ the integral pairs on p.~134 of \cite{E} are obtained by multiplying both polynomials by $3/2,9,81/20$, respectively. This common scaling preserves vanishing. With $|z_1|<10^{-6}$ and $\Delta\ge444$, the ideal-norm estimates \cite[(43)--(46)]{E} give $|\xi_1|<0.12\,\Delta$ in each case of vanishing,
contradicting $(5.5)$. The erratum \cite{E2} concerns only the unused proposition on p.~120 of \cite{E}. In the proof of \cite[Lemma~6.3, p.~1524]{B}, the coefficient of $xy^2$ in $F_4$ should be $-49368$ in place of $-49638$. With this correction direct multiplication gives $F_4 A_4^*-G_4 B_4^*=296352x^3y^4$ as required, and the bound \cite[(6.11)]{B} is unchanged.

The six steps on p.~1526 of \cite{B}, for $(r,g)=(1,1),(1,0),(2,0),(3,0),(4,0),(5,0)$, give $Y>1.428\,\Delta^{-5}X^{17}$. From here on we use only $g=1$, and we first show that
\[ \Sigma_{r,1}=\frac{\eta_2}{\xi_2}A_{r,1}(z_1)-\frac{\eta_1}{\xi_1}B_{r,1}(z_1)\ne0\qquad\text{for every }r\ge1 . \]
As $|\eta_j/\xi_j|=1$, it suffices that $|A_{r,1}(z_1)|\ne|B_{r,1}(z_1)|$. Put $f(T)=A_{r,1}(1-T)$ and $h(T)=B_{r,1}(1-T)$, polynomials with rational coefficients of degrees $r$ and $r-1$. By \cite[(19)]{E},
$f(T)-T^{1/3}h(T)=O((T-1)^{2r})$ near $T=1$; using this at $T$ and at $1/T$, the polynomial $T^r\bigl(f(T)f(1/T)-h(T)h(1/T)\bigr)$, of degree at most $2r$, vanishes to order at least $2r$ at $T=1$. So it is
$c\,(T-1)^{2r}$, where $c$ is its coefficient of $T^{2r}$, the product of the leading coefficient of $f$ and of $f(0)=A_{r,1}(1)$:
\[ T^r\bigl(f(T)f(1/T)-h(T)h(1/T)\bigr)=\binom{r-2/3}{r}\binom{r-1/3}{r}(T-1)^{2r} . \]
At $T=1-z_1$ we have $|T|=1$ and $1/T=\bar T$, so $|A_{r,1}(z_1)|^2-|B_{r,1}(z_1)|^2$ has absolute value $\binom{r-2/3}{r}\binom{r-1/3}{r}|z_1|^{2r}\ne0$.

Now \cite[Lemma~6.2]{B} gives, for every $r\ge6$,
\begin{equation}\label{n:eq:D4}
1<c_1(r,1)\,\Delta^{1/3}X^{3r}Y^{-2}+c_2(r,1)\,\Delta^{r-1/6}\,Y X^{-3r},
\end{equation}
with the values of the table on p.~1522 of \cite{B} for $r=6,7,8$, and with $c_1(r,1)\le4^r/2$, $c_2(r,1)\le2.3^r/2$ for $r\ge9$. Using $X>0.24\,\Delta$ and $\Delta\ge72000$, successive application of \eqref{n:eq:D4} for
$r=6,7,8$, with $(c_1,c_2)=(42.1,2.4)$, $(547.0,16.9)$, $(745.9,13.0)$, bounds the first term by $10^{-16}$, $0.021$ and $0.0015$, and gives $Y>d_r\Delta^{1/6-r}X^{3r}$ with $d_6=0.9/2.4$, $d_7=0.9/16.9$, $d_8=2.3^{-8}$.
If $Y>2.3^{-r}\Delta^{1/6-r}X^{3r}$ for some $r\ge8$, the first term of \eqref{n:eq:D4} for $r+1$ is less than
\[ \frac{4^{r+1}}2\,2.3^{2r}\,0.24^{3-3r}\,72000^{3-r}, \]
which is less than $0.431$ for $r=8$ and decreases by a factor less than $0.022$ when $r$ increases by one; so the second term is larger than $0.569$, and $Y>2.3^{-r-1}\Delta^{1/6-r-1}X^{3r+3}$. Hence
$Y>\Delta^{1/6}\bigl(X^3/(2.3\,\Delta)\bigr)^r$ for all $r\ge8$, which is absurd, because $X^3>(0.24\,\Delta)^3>2.3\,\Delta$.

(ii) For three solutions of one type which are not tiny, two applications of \cite[Lemma~5.2]{B} give $|\xi|>0.987^3\Delta/4>0.24\,\Delta$ for the third; so the third is large, and (i) gives (ii).

The change in the induction also avoids a numerical slip in the display after (7.2) on p.~1527 of \cite{B}: the values $16.9$ and $13.0$ given there for $c_1(r+2,1)$, $r=5,6$, are $c_2(7,1)$ and $c_2(8,1)$, while
$c_1(7,1)=547.0$ and $c_1(8,1)=745.9$; with these values the bound printed there is $9.74$, not less than $0.301$, for $r=5$ and $\Delta=72000$. The original induction can also be repaired by using the first of the two
inequalities in (7.2): the bound becomes $c_1(r+2,1)\bigl(c_2(r+1,1)/0.999\bigr)^2\,0.24^{-3r}\Delta^{2-r}$, which is less than $0.017$ for $r=5$ and less than $0.0012$ for $r=6$.
\end{proof}

\section{At most two small solutions of each type}\label{n:sec:tiny}

\begin{proposition}\label{n:thm:tiny}
Let $D\ge24000$, so that $\rho\ge1.68$.
\begin{itemize}
\item[(i)] For two different solutions $P,Q$ of the same type with $T_P\le T_Q$: $\ T_Q\ge2T_P+\rho-0.035$; in particular $T_Q\ge\rho+0.196$.
\item[(ii)] No type has three small solutions.
\end{itemize}
\end{proposition}
\begin{proof}
(i) Put $x=T_Q-2T_P-\rho$ and $E=e^{T_P-2T_Q+\theta_P-\rho}$. By Lemma~\ref{n:lem:same}, $1\le e^{x+\theta_Q}+E$, so $x\ge\log(1-E)-\theta_Q$. The function $\theta(T)-T$ decreases, so $\theta_P-T_P<0.2311$, its value at
$T=\frac16\log2$; with $T_Q\ge T_P$ this gives $E\le e^{0.2311-\rho}<0.235$, and $\theta_Q<0.3466$; so $x>-0.62$ and $T_Q\ge2\cdot\frac16\log2+\rho-0.62>\rho-0.389$. Now $T_P-2T_Q-\rho=-3T_P-3\rho-2x$, and
$\theta(T)<3T$ for $T>\frac16\log2$ \textup{(}$3T-\theta(T)$ increases and vanishes at $\frac16\log2$\textup{)}; so $E\le e^{1.24-3\rho}<0.0224$, and $\theta_Q\le\frac12e^{-3(\rho-0.389)}<0.0105$. Hence
$x\ge\log(1-0.0224)-0.0105>-0.035$, and $T_Q\ge0.231+\rho-0.035$.

(ii) Suppose a type has three small solutions, with parameters $a<b<c$, and use the coordinates $(\tau,o)$ of this type; the three points are $(a,o_a)$, $(b,o_b)$, $(c,o_c)$ with $|o_a|=2\theta(a)$, etc. By (i) and
\eqref{n:eq:sizes},
\[ b-a\ge a+\rho-0.035,\quad c-b\ge b+\rho-0.035>b-a,\quad b\ge\rho+0.196,\quad c-b\le4\rho-0.5245,\quad c-a<5\rho . \]
So $|o_a|<0.694$, $|o_b|\le e^{-3(\rho+0.196)}<0.0036$ and $|o_c|<10^{-6}$. The differences $\lambda=u(B)-u(A)$ and $\lambda'=u(C)-u(B)$ are in $\Lambda$, and
\[ |\tau(\lambda)o(\lambda')-\tau(\lambda')o(\lambda)|=|(c-b)\,o_a-(c-a)\,o_b+(b-a)\,o_c|\le0.694\,(4\rho-0.5245)+0.0038\cdot5\rho . \]
This is less than $\frac14(3\rho-0.72)^2$: the difference is $2.25\rho^2-3.875\rho+0.493603$, which is increasing for $\rho\ge0.87$ and larger than $0.33$ at $\rho=1.68$. By Lemma~\ref{n:lem:lattice}, $\lambda$ and $\lambda'$ are linearly
dependent, that is, $(c-b)(o_b-o_a)=(b-a)(o_c-o_b)$. But $\operatorname{arsinh}y\ge0.98\,y$ for $0\le y\le2^{-3/2}$, so $\theta(b)/\theta(a)\le e^{-3(b-a)}/0.98<0.011$ \textup{(}$b-a\ge\rho+0.08$\textup{)}; hence
$|o_c-o_b|\le2\theta(b)+2\theta(c)<0.03\,|o_b-o_a|$, while $c-b>b-a$. This is a contradiction.
\end{proof}

In particular a tiny solution and two further small solutions of its type are impossible, and the type of a tiny solution has at most one further small solution.

\section{At most six small solutions}\label{n:sec:six}

\begin{corollary}\label{n:cor:six}
Let $D\ge24000$. Each type has at most two small solutions and at most one large one. So there are at most six small and at most three large solutions, and $N_F\le9$; if $N_F=9$, each type has two small solutions and one large one.
\end{corollary}
\begin{proof}
Proposition~\ref{n:thm:tiny}(ii) and Proposition~\ref{n:prop:B}(i); note that $\Delta=3D\ge72000$.
\end{proof}

\section{Six small solutions: notation and facts}\label{e:sec:not}

We use the notation of Section~\ref{n:sec:inv}: $F=\prod_l(X-\alpha_lY)$ with $F(1,0)=1$, the linear forms $\lambda_l$ with $\sum_l\lambda_l=0$, $\prod_l\lambda_l=F$; for a solution $Q$ its
\emph{type} $i$ \textup{(}the index of the smallest $|\lambda_l(Q)|$\textup{)}, $T(Q)=-\frac12\log|\lambda_i(Q)|$, and $u(Q)=(\log|\lambda_l(Q)|)_l$ in the plane $\cH=\{u\in\R^3:\ u_1+u_2+u_3=0\}$.
Indices are taken modulo $3$. Put
\[ r_1=(-2,1,1),\ r_2=(1,-2,1),\ r_3=(1,1,-2);\quad \omega_1=(0,1,-1),\ \omega_2=(-1,0,1),\ \omega_3=(1,-1,0), \]
so $\sum r_i=\sum\omega_i=0$ and $\omega_i=\frac13(r_{i+2}-r_{i+1})$. By \eqref{n:eq:u}, for a solution $Q$ of type $i$
\begin{equation}\label{e:eq:uQ}
u(Q)=T\,r_i+\varepsilon\,\omega_i,\qquad T=T(Q),\quad \varepsilon=\varepsilon(Q)=\pm\theta(T),\quad \sinh\theta(T)=\tfrac12e^{-3T}.
\end{equation}
For $u\in\cH$ let $\spr(u)=\max u_l-\min u_l$; it is a norm on $\cH$, $\spr(r_i)=3$, $\spr(\omega_i)=2$, and $\spr(xr_1+yr_2)=3\max(|x|,|y|,|x-y|)$.
On $\cH$ we use the alternating form
\[ A(u,u')=u_1u_2'-u_2u_1'\ \ (=u_2u_3'-u_3u_2'=u_3u_1'-u_1u_3'), \]
for which
\begin{equation}\label{e:eq:Atable}
A(r_i,r_{i+1})=3,\qquad A(r_i,\omega_i)=-2,\qquad A(r_i,\omega_{i\pm1})=1,\qquad A(\omega_i,\omega_{i+1})=1.
\end{equation}
In the coordinates $(\tau,o)$ of Section~\ref{n:sec:inv} for any type, $|A(u,u')|=|\tau o'-\tau'o|$.

Let $\Lambda\subset\cH$ be the lattice of the vectors $(\log|\eta_l|)_l$, $\eta\in\Z[\alpha]^\times$. For two solutions $u(Q)-u(P)\in\Lambda$. Let $V>0$ be the covolume of $\Lambda$ for the form $A$, so that
$A(\lambda,\lambda')\in V\Z$ for $\lambda,\lambda'\in\Lambda$.

\smallskip\noindent\textbf{Facts.} Let $\rho\ge3.5$ \textup{(}so $D\ge e^{21}$ and $\Delta\ge72000$\textup{)}, and put $\gamma=8.5\cdot10^{-5}$.
\begin{itemize}
\item[(F1)] $T>\frac16\log2=0.1155\ldots$, $0<\theta(T)\le\frac12e^{-3T}$, $\theta(T)<0.3466$, $\theta(T)<3T$, and $\theta'(T)=-3\tanh\theta(T)$. \textup{(}\eqref{n:eq:theta}; $3T-\theta(T)$ is increasing and vanishes at $T=\frac16\log2$.\textup{)}
\item[(F2)] A small solution has $T\le\Tm:=5\rho-0.3285$. A solution which is not tiny has $T\ge\frac\rho2-0.078$. At most one solution is tiny. \textup{(}\eqref{n:eq:sizes} and Lemma~\ref{n:lem:two}.\textup{)}
\item[(F3)] For two different solutions $P,Q$: $\ T_P+T_Q\ge\rho-0.1439-\frac12\log(1+e^{-6T_P})-\frac12\log(1+e^{-6T_Q})$.
\textup{(}Lemma~\ref{n:lem:two}: $H(P)H(Q)\ge\frac34D$, and $H=D^{1/3}(e^{2T}+e^{-4T})$; $\frac12\log\frac43=0.1438\ldots$\textup{)}
\item[(F4)] For two different solutions of the same type, $T_P\le T_Q$: $\ T_Q\ge2T_P+\rho-\gamma$. \textup{(}For $\rho\ge5$: $T_Q\ge2T_P+\rho-10^{-6}$.\textup{)}
\item[(F5)] Every non-zero $\lambda\in\Lambda$ has $\spr(\lambda)\ge S_0:=3\rho-\log2-2\log(1+e^{-(3\rho-0.72)})\ge3\rho-0.6933$, and $V\ge V_0:=\frac14S_0^2$. \textup{(}Lemma~\ref{n:lem:lattice}: $S\ge3\rho-0.72$, $3\rho\le S+\log2+2\log(1+e^{-S})$, and the covolume argument there. For $\rho\ge5$: $S_0\ge3\rho-0.6932$.\textup{)}
\item[(F6)] Each type has at most two small solutions and at most one large solution. \textup{(}Propositions~\ref{n:prop:B} and~\ref{n:thm:tiny}.\textup{)}
\end{itemize}

\begin{proof}[Proof of \textup{(F4)}]
By Lemma~\ref{n:lem:same}, $1\le e^{x+\theta_Q}+E$ with $x=T_Q-2T_P-\rho$ and $E=e^{T_P-2T_Q+\theta_P-\rho}$. First, $T_Q\ge T_P$ and $\theta_P-T_P<0.2311$ give $E\le e^{-\rho+0.2311}<0.0381$, so
$x\ge\log(1-E)-\theta_Q\ge-0.3855$. Then $T_Q\ge\frac13\log2+\rho-0.3855>\rho-0.1545$, so $\theta_Q\le\frac12e^{-3(\rho-0.1545)}<2.19\cdot10^{-5}$; and $T_P-2T_Q-\rho\le-3T_P-3\rho+0.771$, so $E\le e^{\theta_P-3T_P}e^{-3\rho+0.771}<5.96\cdot10^{-5}$. Hence $x>\log(1-5.96\cdot10^{-5})-2.19\cdot10^{-5}>-8.16\cdot10^{-5}$.
For $\rho\ge5$ the same two steps give $E<0.0085$, $x\ge-0.356$, then $E<6.3\cdot10^{-7}$, $\theta_Q<3\cdot10^{-7}$ and $x>-10^{-6}$.
\end{proof}

\section{Six small solutions and three lines}\label{e:sec:lines}

Let $\rho\ge3.5$ and suppose there are six small solutions. By (F6) they are $A_i,B_i$ of type $i$ \textup{(}$i=1,2,3$\textup{)}; we write
\[ a_i=T(A_i)<b_i=T(B_i),\quad \ell_i=b_i-a_i,\quad \varepsilon_i=\varepsilon(A_i),\quad \varepsilon_i'=\varepsilon(B_i),\quad \eta_i=\varepsilon_i'-\varepsilon_i,\quad \kappa_i=\eta_i/\ell_i, \]
\[ v_i=u(B_i)-u(A_i)=\ell_i\,(r_i+\kappa_i\omega_i)\in\Lambda,\qquad e_i=\frac{b_i\varepsilon_i-a_i\varepsilon_i'}{\ell_i},\qquad d_i=3+\kappa_{i+1}-\kappa_i+\kappa_i\kappa_{i+1}. \]
By (F4) and (F2), $\ell_i\ge a_i+\rho-\gamma$ and $b_i\le\Tm$; so $a_i<\ell_i$, $b_i<2\ell_i$, $a_i\le2\rho-0.16$, $\theta(b_i)<10^{-4}\theta(a_i)$, and
\begin{equation}\label{e:eq:sizes}
|e_i|\le2.001\,\theta(a_i),\qquad \ell_i|e_i|\le b_i\theta(a_i)+a_i\theta(b_i),\qquad |\kappa_i|\le1.001\,\theta(a_i)/\ell_i .
\end{equation}
Let $\cL_i$ be the line through $u(A_i)$ and $u(B_i)$. It contains the point $u(A_i)-\frac{a_i}{\ell_i}v_i=e_i\omega_i$.

\begin{lemma}\label{e:lem:lines}
Let $j=i+1$, $k=i+2$.
\begin{itemize}
\item[(i)] $A(v_i,v_j)=\ell_i\ell_jd_i>0$. So $N_k:=A(v_i,v_j)/V$ is a positive integer, and $N_1v_1+N_2v_2+N_3v_3=0$.
\item[(ii)] The lines $\cL_i$ and $\cL_j$ meet in the point $u(A_i)+s_{ij}v_i$, and $\cL_i$, $\cL_k$ in $u(A_i)+s_{ik}v_i$, where
\[ s_{ij}+\frac{a_i}{\ell_i}=\frac{e_i(1-\kappa_j)+2e_j}{\ell_id_i},\qquad s_{ik}+\frac{a_i}{\ell_i}=-\frac{e_i(1+\kappa_k)+2e_k}{\ell_id_k},\qquad N_ks_{ij}\in\Z,\quad N_js_{ik}\in\Z . \]
\item[(iii)] $\ \ell_id_id_k\,(s_{ij}-s_{ik})=e_i\,(6-2\kappa_j+2\kappa_k+2\kappa_j\kappa_k)+2e_jd_k+2e_kd_i$.
\item[(iv)] If the three lines are not concurrent, then for each $i$
\begin{equation}\label{e:eq:quantum}
\bigl|\,e_i\,(6-2\kappa_j+2\kappa_k+2\kappa_j\kappa_k)+2e_jd_k+2e_kd_i\,\bigr|\ \ge\ \frac{V^2}{\ell_1\ell_2\ell_3}.
\end{equation}
\item[(v)] $A\bigl(u(A_j)-u(A_i),v_j\bigr)=-\ell_j\,\Omega_j$ and $A\bigl(u(A_k)-u(A_i),v_k\bigr)=\ell_k\,\Omega_k$, where
\[ \Omega_j=3a_i-\varepsilon_i+\kappa_j(a_i+\varepsilon_i)-2e_j,\qquad \Omega_k=3a_i+\varepsilon_i-\kappa_k(a_i-\varepsilon_i)+2e_k ; \]
so $\ell_j\Omega_j\in V\Z$ and $\ell_k\Omega_k\in V\Z$.
\end{itemize}
\end{lemma}
\begin{proof}
(i) By \eqref{e:eq:Atable}, $A(r_i+\kappa_i\omega_i,\ r_j+\kappa_j\omega_j)=3+\kappa_j-\kappa_i+\kappa_i\kappa_j$; and $|\kappa|<0.1$ by \eqref{e:eq:sizes}. In a plane, $A(v_2,v_3)v_1+A(v_3,v_1)v_2+A(v_1,v_2)v_3=0$.

(ii) The point $u(A_i)+sv_i$ is on $\cL_j$ if and only if $A(u(A_i)-u(A_j)+sv_i,\ v_j)=0$; so $s_{ij}=-A(u(A_i)-u(A_j),v_j)/A(v_i,v_j)$. The numerator is in $V\Z$ and the denominator is $\pm N_kV$ \textup{(}$\pm N_jV$ for the pair $i,k$\textup{)}:
this gives the two integrality statements. Writing the points of $\cL_i$ as $e_i\omega_i+\sigma v_i$, $\sigma=s+a_i/\ell_i$, the equation is $A(e_i\omega_i-e_j\omega_j,v_j)+\sigma A(v_i,v_j)=0$, and by \eqref{e:eq:Atable}
$A(e_i\omega_i-e_j\omega_j,\ r_j+\kappa_j\omega_j)=e_i(-1+\kappa_j)-2e_j$. The pair $i,k$ is the same computation with $A(v_i,v_k)=-\ell_i\ell_kd_k$ and $A(e_i\omega_i-e_k\omega_k,\ r_k+\kappa_k\omega_k)=e_i(-1-\kappa_k)-2e_k$.

(iii) follows from (ii) and $(1-\kappa_j)d_k+(1+\kappa_k)d_i=6-2\kappa_j+2\kappa_k+2\kappa_j\kappa_k$.

(iv) If $s_{ij}=s_{ik}$, the three lines pass through one point. Otherwise $|s_{ij}-s_{ik}|\ge1/(N_jN_k)$ by (ii), and $N_jN_k=\ell_i^2\ell_j\ell_kd_id_k/V^2$ by (i); now use (iii).

(v) $A(u(A_j),v_j)=A(a_jr_j+\varepsilon_j\omega_j,\ \ell_jr_j+\eta_j\omega_j)=2(\ell_j\varepsilon_j-a_j\eta_j)=2\ell_je_j$, and by \eqref{e:eq:Atable}
$A(a_ir_i+\varepsilon_i\omega_i,\ r_j+\kappa_j\omega_j)=3a_i+\kappa_ja_i-\varepsilon_i+\kappa_j\varepsilon_i$, $\ A(a_ir_i+\varepsilon_i\omega_i,\ r_k+\kappa_k\omega_k)=-3a_i+\kappa_ka_i-\varepsilon_i-\kappa_k\varepsilon_i$.
\end{proof}

The numerical checks used $2000$ random configurations for this section, Lemma~\ref{e:lem:X} and Proposition~\ref{e:prop:class}(a) \textup{(}\texttt{eight\_identities.py}\textup{)}. For the identities of Lemma~\ref{e:lem:k1}, \texttt{eight2\_identities.py} evaluated $993$ of $1000$ trials, skipping seven with $n_2<1$.
The forms of discriminants $49,81,229,361$ illustrate rational intersection parameters and nonconcurrence \textup{(}\texttt{quantum\_test.py}\textup{)}.

\section{The three lines are concurrent}\label{e:sec:N}

\begin{proposition}\label{e:prop:N}
Let $\rho\ge3.5$. Then the lines $\cL_1,\cL_2,\cL_3$ pass through one point.
\end{proposition}
\begin{proof}
Suppose not. Number the types cyclically so that $a_3=\min a_i$, and write $T_0=a_3$, $\theta_0=\theta(T_0)$, $\varepsilon_0=\varepsilon_3$.

\emph{Sizes.} For $j=1,2$ we have $a_j\ge T_0$; $a_j\ge\frac\rho2-0.078$ \textup{(}if $A_3$ is tiny then $A_j$ is not, by \textup{(F2)}; if $A_3$ is not tiny, $a_j\ge T_0\ge\frac\rho2-0.078$\textup{)}; and (F3) for $A_3$, $A_j$, where
$\frac12\log(1+e^{-6a_j})<0.0023$. So
\[ a_j\ \ge\ \alpha:=\max\Bigl(T_0,\ \ \tfrac\rho2-0.078,\ \ \rho-\tfrac12\log\tfrac43-0.0023-T_0-\tfrac12\log(1+e^{-6T_0})\Bigr),\qquad \ell_j\le\ell^*:=\Tm-\alpha, \]
and by \eqref{e:eq:sizes}, with $\ell_j\ge\alpha+\rho-\gamma$,
\[ |e_j|\le\bar e:=2.001\,\theta(\alpha),\qquad |\kappa_j|\le\bar\kappa:=\frac{1.001\,\theta(\alpha)}{\alpha+\rho-\gamma}\qquad(j=1,2);\qquad \theta(\alpha)<3.4\cdot10^{-3} . \]

\emph{The determinants with $A_3$.} By Lemma~\ref{e:lem:lines}(v) with $i=3$: $\ell_1\Omega_1=k_1V$ and $\ell_2\Omega_2=k_2V$ with integers $k_1,k_2$, and
\[ |\Omega_1-(3T_0-\varepsilon_0)|\le\omega,\qquad |\Omega_2-(3T_0+\varepsilon_0)|\le\omega,\qquad \omega:=\bar\kappa(T_0+\theta_0)+2\bar e<0.018 . \]
We claim $k_1,k_2\ge1$. The larger of $\Omega_1,\Omega_2$ is at least $3T_0+\theta_0-\omega>0$. If the smaller were $\le0$, then $3T_0-\theta_0\le\omega$, the larger would be at most $3T_0+\theta_0+\omega\le2\theta_0+2\omega<0.73$,
and for its index $j$ we would get $V\le k_jV=\ell_j\Omega_j<0.73\,(4.5\rho-0.25)<V_0$, against (F5). So $\ell_j\Omega_j=k_jV\ge V$ for $j=1,2$, and therefore
\begin{equation}\tag{N1}
3T_0-\theta_0+\omega\ \ge\ \frac{V}{\max(\ell_1,\ell_2)}\ \ge\ \frac{V_0}{\ell^*},\qquad\qquad k_j\le\frac{\ell^*\,(3T_0+\theta_0+\omega)}{V_0}\quad(j=1,2).
\end{equation}

\emph{The quantum.} Multiply \eqref{e:eq:quantum} for $i=3$ \textup{(}$j=1$, $k=2$\textup{)} by $\ell_3$. By \eqref{e:eq:sizes}, $\ell_3|e_3|\le\Tm\theta_0+T_0\,\theta(2T_0+\rho-\gamma)$; the factor of $e_3$ is at most $6(1+2\bar\kappa)$;
$d_2+d_3=6+\kappa_1-\kappa_2+\kappa_3(\kappa_1+\kappa_2)<6.01$; and $\ell_3\le\Tm$. So
\begin{equation}\tag{N2}
6(1+2\bar\kappa)\bigl(\Tm\theta_0+T_0\,\theta(2T_0+\rho-\gamma)\bigr)+12.3\,\Tm\,\bar e\ \ \ge\ \ \frac{V^2}{\ell_1\ell_2}\ \ge\ \Bigl(\frac{V_0}{\ell^*}\Bigr)^2 .
\end{equation}
\textup{(N1)} and \textup{(N2)} are inequalities between explicit functions of $\rho$ and $T_0$, $\ \frac16\log2<T_0\le\frac12(\Tm-\rho)+\gamma$.

\emph{The case $\rho\ge5$: \textup{(N1)} and \textup{(N2)} are incompatible.} Here we use the constants $10^{-6}$ and $0.6932$ of \textup{(F4)}, \textup{(F5)} for $\rho\ge5$; then $\theta(\alpha)<3.6\cdot10^{-4}$ and $\omega<0.002$.
For $\rho\ge8$: $\ell^*\le4.5\rho-0.25$ and $V_0/\ell^*\ge\frac\rho2-0.21$; (N1) gives $T_0\ge\frac\rho6-0.071$; then the left side of (N2) is at most
$3.001\cdot5\rho\,e^{-\rho/2+0.213}+0.03<18.6\,\rho\,e^{-\rho/2}+0.03<2.8$, and the right side is at least $(\frac\rho2-0.21)^2>14$.
For $5\le\rho\le8$ we compared the two inequalities on a closed grid of steps $0.002$ in $\rho$ and $0.0005$ in $T_0$.
In the verification by directed rounding we replace $\frac12\log(4/3)+0.0023$ by the larger number $0.1462$
and use $V_0\ge(3\rho-0.6932)^2/4$. This decreases the lower bound for $\alpha$, increases the upper bound for
$\ell^*$ and relaxes both necessary inequalities.
On each rectangle one bounds $\alpha$ from below using that $T+\frac12\log(1+e^{-6T})$ increases for $T\ge(\log 2)/6$.
The left sides are bounded above and the right sides below by monotonicity of the individual factors.
In every cell where (N1) can hold, the rightmost member of (N2) is at least $1.024$ times its left side, a contradiction.
The computation can group cells into larger rectangles whenever the same comparison holds throughout the rectangle.
The high range is covered by $91$ such rectangles and the low range below by $128$.
The programs \texttt{grids.py} and \texttt{check\_csv.py} generate and independently verify this cover.

\emph{The case $3.5\le\rho<5$.} The same grid computation with $\gamma=0.000085$ and $V_0\ge(3\rho-0.6933)^2/4$ gives the following bounds wherever (N2) can hold.
\begin{equation}\label{e:eq:k1}
T_0\le1.019\qquad\text{and}\qquad \ell^*\,(3T_0+\theta_0+\omega)\le0.952\cdot2V_0 .
\end{equation}
By (N1), $k_1=k_2=1$; and, since $T+\frac12\log(1+e^{-6T})$ increases for $T>\frac16\log2$, we have $a_1,a_2\ge\alpha\ge3.5-0.1462-1.019-0.0012>2.333$. This is impossible by Lemmas~\ref{e:lem:k1} and~\ref{e:lem:k1enum} of the next section.
\end{proof}

\section{\texorpdfstring{Non-concurrent lines with $k_1=k_2=1$}{Non-concurrent lines with k1=k2=1}}\label{e:sec:k1}

We keep the notation of the proof of Proposition~\ref{e:prop:N}: the lines are not concurrent, $a_3=T_0$ is the smallest of the $a_i$, and $\ell_1\Omega_1=\ell_2\Omega_2=V$. Let $N=N_3$, so $A(v_1,v_2)=NV$, and
\[ f_1=\frac{v_1}N,\qquad f_2=\frac{v_2}N,\qquad \lambda_j=\frac{\ell_j}N,\qquad\text{so}\quad f_j=\lambda_j\,(r_j+\kappa_j\omega_j),\quad A(f_1,f_2)=\frac VN . \]
Let $X$ be the common point of $\cL_1$ and $\cL_2$, and $U_1=T_0+\frac13\varepsilon_0$, $U_2=T_0-\frac13\varepsilon_0$; so $u(A_3)=-U_1r_1-U_2r_2$, and $U_1,U_2>0$ by (F1).

\begin{lemma}\label{e:lem:k1}
There are integers $P,P',n_1,n_2$ with $0<P,P'<N$ and $n_1,n_2\ge2$ such that
\begin{align*}
u(A_1)&=X+Pf_1, & u(B_1)&=X+(P+N)f_1, & u(A_3)&=X-f_1-f_2,\\
u(A_2)&=X+P'f_2, & u(B_2)&=X+(P'+N)f_2, & u(B_3)&=X-n_1f_1-n_2f_2 ,
\end{align*}
\begin{equation}\label{e:eq:lat}
\begin{gathered}
\Lambda=\{xf_1+yf_2:\ x,y\in\Z,\ x\equiv(P+1)\,y \bmod N\},\\
(P+1)(P'+1)\equiv1,\qquad (P+1)(n_2-1)\equiv n_1-1\pmod N.
\end{gathered}
\end{equation}
Moreover, with $t_1=a_1-\frac PN\ell_1$, $t_2=a_2-\frac{P'}N\ell_2$ and $\hat e_1=\varepsilon_1-\frac PN\eta_1$,
\begin{align}
\lambda_1&=U_1+\delta_1, & \delta_1&=t_1-\tfrac13\hat e_1+\tfrac1{3N}(\eta_1-2\eta_2), & a_1&=P\lambda_1+t_1,\notag\\
\lambda_2&=U_2+\delta_2, & \delta_2&=-\tfrac23\hat e_1+\tfrac1{3N}(2\eta_1-\eta_2), & a_2&=P'\lambda_2+t_2,\label{e:eq:k1rel}\\
n_1\lambda_1&=b_3+\tfrac13\varepsilon_3'+\delta_1', & \delta_1'&=t_1-\tfrac13\hat e_1+\tfrac1{3N}(n_1\eta_1-2n_2\eta_2), &&\notag\\
n_2\lambda_2&=b_3-\tfrac13\varepsilon_3'+\delta_2', & \delta_2'&=-\tfrac23\hat e_1+\tfrac1{3N}(2n_1\eta_1-n_2\eta_2). &&\notag
\end{align}
If $\theta_\alpha$ is an upper bound for $\theta(a_1)$ and $\theta(a_2)$, then $|t_1|,|t_2|\le2.02\,\theta_\alpha$, $|\hat e_1|\le2.01\,\theta_\alpha$, $|\eta_1|,|\eta_2|\le1.001\,\theta_\alpha$, and so
\begin{align*}
|\delta_1|&\le\bigl(2.69+\tfrac{1.001}N\bigr)\theta_\alpha, & |\delta_1'|&\le\bigl(2.69+\tfrac{1.001(n_1+2n_2)}{3N}\bigr)\theta_\alpha,\\
|\delta_2|&\le\bigl(1.34+\tfrac{1.001}N\bigr)\theta_\alpha, & |\delta_2'|&\le\bigl(1.34+\tfrac{1.001(2n_1+n_2)}{3N}\bigr)\theta_\alpha .
\end{align*}
Finally, with $s=n_1+n_2$,
\begin{equation}\label{e:eq:curve}
\Bigl|\varepsilon_0-\frac{3\,(n_2-n_1)}{s}\,T_0\Bigr|\le E_1:=\frac3s\Bigl(n_1|\delta_1|+n_2|\delta_2|+|\delta_1'|+|\delta_2'|+\tfrac23\theta(b_3)\Bigr).
\end{equation}
\end{lemma}
\begin{proof}
By Lemma~\ref{e:lem:lines}(ii), $X=u(A_1)-w_1v_1=u(A_2)-w_2v_2$ with $Nw_1,Nw_2\in\Z$; put $P=Nw_1$, $P'=Nw_2$. As $\Z v_1+\Z v_2$ has index $N$ in $\Lambda$, we have $\Lambda\subset\Z f_1+\Z f_2$, and all six points lie in
$X+\Z f_1+\Z f_2$. Write $u(A_3)=X-\pi_1f_1-\pi_2f_2$ and $u(B_3)=X-n_1f_1-n_2f_2$ with integers $\pi_j,n_j$. Then $A(u(A_1)-u(A_3),v_1)=\pi_2A(f_2,v_1)=-\pi_2V$ and $A(u(A_2)-u(A_3),v_2)=\pi_1A(f_1,v_2)=\pi_1V$;
by Lemma~\ref{e:lem:lines}(v) these are $-\ell_1\Omega_1=-V$ and $\ell_2\Omega_2=V$. So $\pi_1=\pi_2=1$.

The lattice $\Z Nf_1+\Z((P+1)f_1+f_2)$ is contained in $\Lambda$ \textup{(}its generators are $v_1$ and $u(A_1)-u(A_3)$\textup{)} and has covolume $N\,A(f_1,f_2)=V$; so it is $\Lambda$, which is the first statement of \eqref{e:eq:lat}. The two congruences say that
$u(A_2)-u(A_3)=f_1+(P'+1)f_2$ and $u(B_3)-u(A_3)=-(n_1-1)f_1-(n_2-1)f_2$ are in $\Lambda$.

For \eqref{e:eq:k1rel} we compare coefficients of $r_1$ and $r_2$, using $\omega_1=-\frac13(r_1+2r_2)$, $\omega_2=\frac13(2r_1+r_2)$, $\omega_3=\frac13(r_2-r_1)$. As in Lemma~\ref{e:lem:X}, $X=t_1r_1+\hat e_1\omega_1=(t_1-\frac13\hat e_1)r_1-\frac23\hat e_1r_2$. Further
$f_1+f_2=(\lambda_1-\frac13\lambda_1\kappa_1+\frac23\lambda_2\kappa_2)r_1+(\lambda_2-\frac23\lambda_1\kappa_1+\frac13\lambda_2\kappa_2)r_2$ with $\lambda_j\kappa_j=\eta_j/N$, and $u(A_3)=-U_1r_1-U_2r_2$; so $u(A_3)=X-f_1-f_2$ gives the first two lines.
In the same way $u(B_3)=b_3r_3+\varepsilon_3'\omega_3=-(b_3+\frac13\varepsilon_3')r_1-(b_3-\frac13\varepsilon_3')r_2$ and $u(B_3)=X-n_1f_1-n_2f_2$ give the last two. Moreover $v_3=u(B_3)-u(A_3)=-(n_1-1)f_1-(n_2-1)f_2$, while $\sum_iN_iv_i=0$ and $f_j=v_j/N_3$ give $v_3=-N_1f_1-N_2f_2$; so $n_j=1+N_j\ge2$;
and $0<P,P'<N$ because $0<w_j<1$ \textup{(}$w_j=(a_j-t_j)/\ell_j$\textup{)}. The formulas $a_j=w_j\ell_j+t_j$ are the definitions of $t_j$; by Lemma~\ref{e:lem:lines}(ii), $t_1=(e_1(1-\kappa_2)+2e_2)/d_1$ and $t_2=-(e_2(1+\kappa_1)+2e_1)/d_1$, which with \eqref{e:eq:sizes} gives the bounds.

Finally, $n_1$ times the first line of \eqref{e:eq:k1rel} minus the third, and $n_2$ times the second minus the fourth, give $n_1U_1-n_2U_2=-n_1\delta_1+n_2\delta_2+\delta_1'-\delta_2'+\frac23\varepsilon_3'$, and $n_1U_1-n_2U_2=(n_1-n_2)T_0+\frac13s\,\varepsilon_0$.
\end{proof}

So in the plane with the basis $f_1,f_2$ \textup{(}$f_j=\lambda_jr_j$ up to $10^{-3}$, and $\lambda_1/\lambda_2\approx n_2/n_1$\textup{)} the six points are $(P,0)$, $(P+N,0)$, $(0,P')$, $(0,P'+N)$, $(-1,-1)$, $(-n_1,-n_2)$, and the lines are not concurrent
exactly because $n_1\ne n_2$: by \eqref{e:eq:curve} the ratio $n_2/n_1$ is, up to the error terms, $(3T_0+\varepsilon_0)/(3T_0-\varepsilon_0)$, which determines $T_0$.

\begin{lemma}\label{e:lem:k1enum}
Let $3.5\le\rho\le5$. There are no six small solutions with non-concurrent lines, $k_1=k_2=1$, $T_0\le1.019$ and $a_1,a_2\ge2.333$.
\end{lemma}
\begin{proof}
We enumerate the integers $(n_1,n_2,N,P)$; $P'$ is determined by \eqref{e:eq:lat}. The original enumeration uses \texttt{eight2\_caseN.py}, part 2.
The independent checks \texttt{nonconcurrent.py} and \texttt{linear.py} cover the same range.

\emph{Ranges.} $N=N_3\le3.0014\,(4.5\rho-0.2505)^2/V_0\le29.99$ as in Proposition~\ref{e:prop:class}(d) below, so $N\le29$. Let $m=\max(n_1,n_2)$ and $\theta_\alpha=\theta(2.333)<4.6\cdot10^{-4}$. By \eqref{e:eq:k1rel} and the bound for $\delta_j'$,
$n_j\ell_j=N(b_3\pm\frac13\varepsilon_3'+\delta_j')\le N(\Tm+0.0013)+1.001\,m\,\theta_\alpha$; for $n_j=m$, with $\ell_j\ge2.333+\rho-\gamma$, this gives $m\,(2.333+\rho-\gamma-0.0005)\le29\,(\Tm+0.0013)$, so $m<98$ for $3.5\le\rho\le5$. The enumeration uses the enlarged box $1\le n_1,n_2\le140$.
There are $277{,}358$ quadruples satisfying the congruences; $3{,}778$ of them have $n_1=n_2$, which is impossible by the next paragraph, and $273{,}580$ remain.

\emph{The scale.} Let $m=|n_2-n_1|$. With $\theta_\alpha=\theta(2.333)<4.6\cdot10^{-4}$ we have $E_1\le17.1\,\theta_\alpha<0.008<\theta(1.019)\le\theta_0$; so by \eqref{e:eq:curve} $n_1\ne n_2$, $\varepsilon_0$ has the sign of $n_2-n_1$, and $|\theta(T_0)-3mT_0/s|\le E_1$.
The function $\theta(T)-3mT/s$ decreases with slope at most $-3m/s$; if $T^*$ is its zero, $|T_0-T^*|\le sE_1/(3m)$. The functions $T\pm\frac13\theta(T)$ are increasing, so this gives intervals for $U_1,U_2$, and then, by \eqref{e:eq:k1rel},
intervals for $\lambda_j$, $\ell_j=N\lambda_j$, $a_j$, $b_3$. The lower bounds for $a_1,a_2$ so obtained may be larger than $2.333$; the script then repeats the computation with the smaller $\theta_\alpha$ \textup{(}up to four times\textup{)}.

\emph{The inequalities.} For each quadruple the script computes the set of $\rho$ allowed by:
$b_3,\ a_1+\ell_1,\ a_2+\ell_2\le\Tm$ \textup{(F2)};
$\ b_3-2T_0,\ \ell_1-a_1,\ \ell_2-a_2\ge\rho-\gamma$ \textup{(F4)};
$\ a_1+a_2\ge\rho-0.1439-e^{-6\alpha}$ and $a_j+T_0\ge\rho-0.1439-\frac12\log(1+e^{-6T_0})-e^{-6\alpha}$ \textup{(F3)};
$\ a_j\ge\frac\rho2-0.078$ \textup{(F2)};
and (F5) for the shortest vector of $\Lambda$: let $c_1=\lambda_1/n_2$, $c_2=\lambda_2/n_1$, $\bar c$ and $\underline c$ upper and lower bounds for both, and
\[ \mu=\min\bigl\{\max(|xn_2|,|yn_1|,|xn_2-yn_1|):\ (x,y)\ne0,\ x\equiv(P+1)y \bmod N\bigr\} ; \]
for the minimising $(x,y)$, $\ \spr(xf_1+yf_2)\le3\max(|x\lambda_1|,|y\lambda_2|,|x\lambda_1-y\lambda_2|)+2(|x\lambda_1\kappa_1|+|y\lambda_2\kappa_2|)\le3\mu\,\bigl(\bar c+2(\bar c-\underline c)+\frac43\bar c\,\bar\kappa\bigr)$,
and this must be at least $S_0\ge3\rho-0.6933$.
The left sides are taken at the ends of their intervals. \emph{Result:} for no quadruple does the set of allowed $\rho$ meet $[3.5,5]$.
\end{proof}

\section{Concurrent lines: the common point and the integer configuration}\label{e:sec:C}

By Proposition~\ref{e:prop:N} the three lines meet in a point $X$. By Lemma~\ref{e:lem:lines}(ii), $X=u(A_i)-w_iv_i$ with $w_i=-s_{i,i+1}=-s_{i,i+2}\in\Q$. Put
\[ W_i=1+w_i,\qquad t_i=a_i-w_i\ell_i,\qquad \hat e_i=W_i\varepsilon_i-w_i\varepsilon_i' . \]

\begin{lemma}\label{e:lem:X}
$X=t_ir_i+\hat e_i\omega_i$ for $i=1,2,3$. Consequently
\[ \hat e_1+\hat e_2+\hat e_3=0,\qquad t_i=\tfrac13(\hat e_{i+1}-\hat e_{i+2}),\qquad t_i-t_{i+1}=-\hat e_{i+2} ; \]
and $t_i=\bigl(e_i(1-\kappa_{i+1})+2e_{i+1}\bigr)/d_i$.
\end{lemma}
\begin{proof}
$X=a_ir_i+\varepsilon_i\omega_i-w_i(\ell_ir_i+\eta_i\omega_i)$. In coordinates the three expressions are $(-2t_1,\ t_1+\hat e_1,\ t_1-\hat e_1)=(t_2-\hat e_2,\ -2t_2,\ t_2+\hat e_2)=(t_3+\hat e_3,\ t_3-\hat e_3,\ -2t_3)$.
The third coordinates give $t_1-t_2=\hat e_1+\hat e_2$, the first $t_2-t_3=\hat e_2+\hat e_3$, the second $t_3-t_1=\hat e_3+\hat e_1$; the sum is $0=2\sum\hat e_i$. Then $-2t_1=t_2-\hat e_2$ and $t_1-t_2=-\hat e_3$ give $3t_1=\hat e_2-\hat e_3$.
The last formula is $t_i=\ell_i(s_{i,i+1}+a_i/\ell_i)$ and Lemma~\ref{e:lem:lines}(ii).
\end{proof}

\begin{lemma}[sizes]\label{e:lem:sizesC}
Let $a^\circ=\frac\rho2-0.56$ and $\theta^\circ=0.01408>\theta(\frac{3.5}2-0.56)$, so that $\theta(a^\circ)\le\theta^\circ$, and $\bar t=0.0284$. Then for $i=1,2,3$
\[ a_i\ge a^\circ,\ \ |e_i|\le2.001\,\theta^\circ,\ \ |t_i|\le2.008\,\theta^\circ\le\bar t,\ \ |\kappa_i|\le\frac{1.001\,\theta^\circ}{\ell_i},\ \ \ell_i\ge1.5\rho-0.5601,\ \ 0<w_i<\tfrac23 . \]
\end{lemma}
\begin{proof}
Let $a_3=\min a_i$. If $A_3$ is not tiny, $a_3\ge\frac\rho2-0.078$. If it is tiny, $A_1,A_2$ are not, so $|e_1|,|e_2|\le2.001\,\theta(\frac\rho2-0.078)$; as $s_{31}=s_{32}$, Lemma~\ref{e:lem:lines}(iii) gives
$5.997\,|e_3|\le2(|e_1|d_2+|e_2|d_3)\le12.01\cdot2.001\,\theta(\frac\rho2-0.078)$, where $d_2+d_3=6+\kappa_1-\kappa_2+\kappa_3(\kappa_1+\kappa_2)$, $|\kappa_1|,|\kappa_2|<0.0007$ and $|\kappa_3|<0.1$. Also $|e_3|\ge\theta(a_3)-\theta(b_3)$; so $\theta(a_3)\le4.02\,\theta(\frac\rho2-0.078)$ and
$a_3\ge\frac\rho2-0.078-\frac13\log4.03>\frac\rho2-0.56$. The bounds for $e_i,\kappa_i$ are \eqref{e:eq:sizes}; the bound for $t_i$ follows from the last formula of Lemma~\ref{e:lem:X}, with $|\kappa|\le0.00301$;
$\ell_i\ge a_i+\rho-\gamma$; and $w_i=(a_i-t_i)/\ell_i$ is positive, and at most $(a_i+0.03)/(a_i+\rho-\gamma)<\frac23$ because $a_i\le2\rho-0.16$.
\end{proof}

\begin{proposition}[the integer configuration]\label{e:prop:class}
There are positive integers $A_1,A_2,A_3,L_1,L_2,L_3$ with $L_1N_1=L_2N_2=L_3N_3$ and $A_i=w_iL_i$, so $0<A_i<L_i$. Let $c_i=\ell_i/L_i$, $c=\min c_i$, $g_i=\eta_i/L_i$, and let
$\Gamma\subset\Z r_1+\Z r_2$ be the lattice generated by $L_1r_1$, $L_2r_2$, $L_3r_3$, $A_1r_1-A_2r_2$, $A_1r_1-A_3r_3$, with $\mu(\Gamma)=\min\{\frac13\spr(\gamma):\ 0\ne\gamma\in\Gamma\}$. Then:
\begin{itemize}
\item[(a)] $c_i-c_{i+1}=\frac13(2g_{i+2}-g_i-g_{i+1})$, and $c\le c_i\le c\,(1+\epsilon)$ with $\epsilon=0.00403$;
\item[(b)] $a_i=c_iA_i+t_i$ and $b_i=c_i(A_i+L_i)+t_i$;
\item[(c)] $c\,\mu(\Gamma)\ge\rho-0.274$;\quad $c\,(L_i-A_i)\ge\rho-0.043$;\quad $c\,(A_i+A_j)\ge\rho-0.216$ \textup{(}$i\ne j$\textup{)};\quad $c\,(A_i+L_i)\le5\rho-0.300$;
\item[(d)] $L_i\le3.43\,L_j$; and, if the types are numbered so that $A_1$, $A_2$ are not tiny, the index of $\Z L_1r_1+\Z L_2r_2$ in $\Gamma$ is at most $29$.
\end{itemize}
\end{proposition}
\begin{proof}
The $w_i$ are rational and the $N_i$ are positive integers; take $L_i=M/N_i$ with $M$ a common multiple such that all $w_iL_i$ are integers. Let $\Phi:\cH\to\cH$ be the linear map with $\Phi(r_i)=v_i/L_i$;
it exists because $\sum v_i/L_i=M^{-1}\sum N_iv_i=0$. Then $\Phi(A_ir_i)=w_iv_i=u(A_i)-X$ and $\Phi((A_i+L_i)r_i)=u(B_i)-X$, so $\Phi(\Gamma)$ is generated by differences of the six points and $\Phi(\Gamma)\subset\Lambda$.

(a) $\Phi(r_i)=c_ir_i+g_i\omega_i$, and $\sum_i\Phi(r_i)=0$ with $\omega_i=\frac13(r_{i+2}-r_{i+1})$ says that $c_m+\frac13(g_{m+1}-g_{m+2})$ does not depend on $m$. Hence the formula, and
$|c_i-c_j|\le\frac43\cdot1.001\,\theta^\circ\max_m L_m^{-1}$. Set $l=1.5\rho-0.5601$, $h_0=\theta(a^\circ)$, $d=\max_i c_i/c-1$. By \eqref{e:eq:sizes} we can use $h_0$ in place of $\theta^\circ$ in this estimate.
Since $1/L_i=c_i/\ell_i$, we get $d\le1.335h_0(1+d)/l$, whence
\[
 d\le d_*:=\frac{1.335h_0}{l-1.335h_0}<0.00403,\qquad
 \max_i|\kappa_i|\le k:=1.001h_0/l<0.00301 .
\]
Both $\rho d_*$ and $\rho k$ decrease for $\rho\ge3.5$, since $h_0$ and $\rho/l$ decrease.

(b) is the definition of $t_i$.

(c) For $\gamma'=xr_1+yr_2\in\Gamma$, $\gamma'\ne0$, put $h=\frac13\spr(\gamma')=\max(|x|,|y|,|x-y|)$.
Then $\Phi(\gamma')-c\gamma'=x(c_1-c)r_1+y(c_2-c)r_2+xg_1\omega_1+yg_2\omega_2$ has spread at most
$3chz$, where $z=2d_*+\frac43(1+d_*)k$, since $|x|+|y|\le2h$.
By (F5), $3\rho-0.6933\le3ch(1+z)$ as $\Phi$ is injective.
Since $\rho z$ decreases and $z(3.5)<0.0121$, we obtain $ch\ge\rho-0.2311-3.5(0.0121)>\rho-0.274$.
By (F4), $c_i(L_i-A_i)\ge\rho-\gamma+t_i$, so
$c(L_i-A_i)\ge\rho-\gamma-\bar t-\rho d_*>\rho-0.043$.
Similarly (F3) gives
$c(A_i+A_j)\ge\rho-0.1439-e^{-6a^\circ}-2\bar t-\rho d_*>\rho-0.216$
for $i\ne j$, since $e^{-6a^\circ}<0.0008$ and $\rho d_*\le3.5(0.00403)$.
Finally (F2) gives $c(A_i+L_i)\le5\rho-0.3285+\bar t<5\rho-0.300$.

(d) $L_i/L_j=(\ell_i/\ell_j)(c_j/c_i)$, with $\ell_i\le\Tm-a^\circ=4.5\rho+0.2315$ and $\ell_j\ge1.5\rho-0.5601$; the quotient is at most $3.408$ at $\rho=3.5$ and decreases, and $3.408\,(1+\epsilon)<3.43$. The index of $\Z v_1+\Z v_2$ in $\Phi(\Gamma)$ divides its index in $\Lambda$, which is $N_3=\ell_1\ell_2d_1/V\le3.0014\,(4.5\rho-0.2505)^2/V_0\le29.99$ \textup{(}the value at $\rho=3.5$; it decreases\textup{)}.
\end{proof}

\section{The list of configurations, and their exclusion}\label{e:sec:list}

\begin{lemma}\label{e:lem:list}
Up to a common factor and the permutations of the types, exactly $44$ integer vectors $(A_1,A_2,A_3;L_1,L_2,L_3)$ with $0<A_i<L_i$ satisfy \textup{(c)} and \textup{(d)} of Proposition~\ref{e:prop:class} for some $\rho\ge3.5$ and some $c>0$. They are listed in Table~\ref{e:tab}.
\end{lemma}
\begin{proof}
A finite enumeration \textup{(}script \texttt{eight2\_caseC.py}\textup{)}. Let $N\le29$ be the index in (d). In the coordinates $(X,Y)=(xN/L_1,\,yN/L_2)$ of $xr_1+yr_2$ the lattice $\Gamma$ becomes a sublattice $G$ of index $N$ in $\Z^2$, containing $N\Z^2$,
the image $(X_3,Y_3)=(NL_3/L_1,NL_3/L_2)$ of $-L_3r_3$, the image $(X_a,-Y_a)$ of $A_1r_1-A_2r_2$ \textup{(}$X_a=NA_1/L_1$, $Y_a=NA_2/L_2$\textup{)}, and the image $(X_a+A_3/Y_3,\ A_3/X_3)$ of $A_1r_1-A_3r_3$, in units where $L=(NY_3,NX_3,X_3Y_3)$. The script runs over $N$, over the sublattices $G$ of index $N$ \textup{(}Hermite normal form\textup{)},
over $(X_3,Y_3)\in G$ with $N/3.43\le X_3,Y_3\le3.43N$, over $0<X_a,Y_a<N$ and over the multiples $A_3<X_3Y_3$ of $\operatorname{lcm}(X_3,Y_3)$; for each vector it computes $\mu(\Gamma)$ and the set of $\rho\ge3.5$ for which the four inequalities (c) have a solution $c$.
For $42$ of the vectors found this set is the whole half-line $\rho\ge3.5$; for $(2,6,6;10,15,15)$ and $(2,6,6;15,15,15)$ it is $3.5\le\rho\le4.554$ \textup{(}the end point is $2277/500$\textup{)}. As a check, a second script \textup{(}\texttt{eight2\_caseC\_brute.py}\textup{)} tests directly, without (d) and without the parametrisation, all integer vectors with $0<A_i<L_i$ and $\max(A_i+L_i)\le48$ against the four inequalities (c): it finds the same $44$.
\end{proof}

In the limit $\rho\to\infty$ the inequalities (c) become $c\min\ge\rho$, $c\max\le5\rho$; they have $80$ solutions with all $A_i>0$, and the margins remove the $38$ of them with $\max(A_i+L_i)=5\min(L_i-A_i)$. The other $42$ are in the list, with the two configurations just named, which are not solutions in the limit.

\begin{table}[ht]
\caption{The $44$ integer configurations $(A;L)$ for $\rho\ge3.5$. Columns: $\mu(\Gamma)$; $\min(L_i-A_i)$; $\min(A_i+A_j)$; $\max(A_i+L_i)$; the test of Proposition~\ref{e:prop:tests} which excludes it \textup{(}for \textup{S} the lower bound obtained for $\tau$, to be compared with $\theta^\circ<0.0141$\textup{)}.}\label{e:tab}
\small
\begin{tabular}{lccccl@{\qquad}lccccl}
\toprule
$(A;L)$&$\mu$&gap&sum&top&test&$(A;L)$&$\mu$&gap&sum&top&test\\
\midrule
$(1,1,1;\,2,2,2)$ & 1 & 1 & 2 & 3 & F & $(2,2,3;\,8,8,6)$ & 2 & 3 & 4 & 10 & S, 0.231 \\
$(1,1,1;\,2,2,3)$ & 1 & 1 & 2 & 4 & F & $(2,2,5;\,8,8,8)$ & 3 & 3 & 4 & 13 & S, 0.241 \\
$(1,1,1;\,2,3,3)$ & 1 & 1 & 2 & 4 & F & $(1,1,1;\,6,6,9)$ & 2 & 5 & 2 & 10 & F \\
$(1,1,1;\,3,3,3)$ & 2 & 2 & 2 & 4 & F & $(1,1,1;\,6,9,9)$ & 2 & 5 & 2 & 10 & F \\
$(1,1,1;\,3,3,4)$ & 1 & 2 & 2 & 5 & F & $(1,1,1;\,9,9,9)$ & 2 & 8 & 2 & 10 & F \\
$(1,1,1;\,3,4,4)$ & 1 & 2 & 2 & 5 & F & $(2,2,4;\,5,10,10)$ & 3 & 3 & 4 & 14 & F \\
$(1,1,1;\,4,4,4)$ & 1 & 3 & 2 & 5 & F & $(1,2,3;\,11,11,11)$ & 3 & 8 & 3 & 14 & F \\
$(1,2,2;\,4,4,4)$ & 2 & 2 & 3 & 6 & F & $(1,2,2;\,12,8,8)$ & 3 & 6 & 3 & 13 & F \\
$(1,1,2;\,5,5,5)$ & 2 & 3 & 2 & 7 & S, 0.252 & $(2,5,6;\,13,13,13)$ & 4 & 7 & 7 & 19 & F \\
$(1,3,3;\,5,5,5)$ & 2 & 2 & 4 & 8 & F & $(2,2,6;\,7,14,14)$ & 4 & 5 & 4 & 20 & F \\
$(1,1,1;\,3,3,6)$ & 2 & 2 & 2 & 7 & F & $(1,3,3;\,5,15,15)$ & 4 & 4 & 4 & 18 & F \\
$(1,1,1;\,3,6,6)$ & 2 & 2 & 2 & 7 & F & $(1,3,3;\,10,15,15)$ & 4 & 9 & 4 & 18 & F \\
$(1,1,1;\,6,6,6)$ & 2 & 5 & 2 & 7 & F & $(1,3,3;\,15,15,15)$ & 4 & 12 & 4 & 18 & F \\
$(1,2,2;\,6,4,4)$ & 2 & 2 & 3 & 7 & F & $(2,6,6;\,10,15,15)$ & 4 & 8 & 8 & 21 & F \\
$(2,2,3;\,4,4,6)$ & 2 & 2 & 4 & 9 & S, 0.192 & $(2,6,6;\,15,15,15)$ & 4 & 9 & 8 & 21 & F \\
$(1,1,3;\,7,7,7)$ & 2 & 4 & 2 & 10 & S, 0.272 & $(3,3,6;\,15,15,10)$ & 4 & 4 & 6 & 18 & S, 0.246 \\
$(1,2,4;\,7,7,7)$ & 3 & 3 & 3 & 11 & F & $(2,2,3;\,16,16,8)$ & 4 & 5 & 4 & 18 & S, 0.263 \\
$(2,3,3;\,7,7,7)$ & 2 & 4 & 5 & 10 & F & $(2,2,3;\,16,16,16)$ & 4 & 13 & 4 & 19 & S, 0.276 \\
$(1,2,2;\,4,8,8)$ & 3 & 3 & 3 & 10 & F & $(2,3,3;\,7,21,21)$ & 5 & 5 & 5 & 24 & F \\
$(1,2,2;\,6,8,8)$ & 2 & 5 & 3 & 10 & F & $(2,3,3;\,14,21,21)$ & 5 & 12 & 5 & 24 & F \\
$(1,2,2;\,8,4,4)$ & 2 & 2 & 3 & 9 & F & $(2,3,3;\,21,21,21)$ & 5 & 18 & 5 & 24 & F \\
$(1,2,2;\,8,8,8)$ & 3 & 6 & 3 & 10 & F & $(3,3,9;\,21,21,14)$ & 5 & 5 & 6 & 24 & S, 0.267 \\
\bottomrule
\end{tabular}
\end{table}

Now let $(A;L)$ be the configuration of Proposition~\ref{e:prop:class}. Write $\theta_i=\theta(a_i)$, $\theta_i'=\theta(b_i)$, $\sigma_i=\operatorname{sign}\varepsilon_i$, and note that $W_i=1+A_i/L_i$ is known exactly. By Lemma~\ref{e:lem:X}
\begin{equation}\label{e:eq:comp}
\sigma_1W_1\theta_1+\sigma_2W_2\theta_2+\sigma_3W_3\theta_3=\beta:=w_1\varepsilon_1'+w_2\varepsilon_2'+w_3\varepsilon_3' .
\end{equation}
Let
\begin{align*}
c^\circ&=\max\Bigl(\frac{\rho-0.274}{\mu(\Gamma)},\ \frac{\rho-0.043}{\min(L_i-A_i)},\ \frac{\rho-0.216}{\min(A_i+A_j)}\Bigr)\ \le\ c,\\
\mathrm{err}_{ji}&=\frac{1.001\,\theta^\circ}{3}\,A_j\Bigl(\frac1{L_i}+\frac1{L_j}+\frac2{L_k}\Bigr)+2\,\bar t\qquad(\{i,j,k\}=\{1,2,3\}) .
\end{align*}

\begin{lemma}\label{e:lem:ratios}
\begin{itemize}
\item[(i)] For $i\ne j$: $\ |a_j-a_i-c_i(A_j-A_i)|\le\mathrm{err}_{ji}$. So $|a_j-a_i|\le\mathrm{err}_{ji}$ if $A_j=A_i$, and $a_j-a_i\ge c^\circ(A_j-A_i)-\mathrm{err}_{ji}$ if $A_j>A_i$.
\item[(ii)] If $A_i=A_j=:A$ and $k$ is the third index, then
\[ |a_j-a_i|\ \le\ \mathrm{err}^{=}_{ij}:=\frac{1.001\,\theta^\circ}3\,A\Bigl(\frac1{L_i}+\frac1{L_j}\Bigr)+\Bigl(\frac{1.001\cdot2A}{3L_k}+1.0001\,W_k\Bigr)\theta_k . \]
\item[(iii)] For $T,T'\ge a^\circ$: $\ \theta(T')/\theta(T)=e^{-3(T'-T)}(1+\nu)$ with $|\nu|<4\cdot10^{-5}$.
\item[(iv)] $\theta_m'\le1.5\cdot10^{-6}\theta_i$ for all $i,m$ with $A_m\ge A_i$; in particular $|\beta|\le\beta^\circ\theta_i$ with $\beta^\circ=3.1\cdot10^{-6}$ if $A_i=\min A$.
\end{itemize}
\end{lemma}
\begin{proof}
(i) By Proposition~\ref{e:prop:class}(b), $a_j-a_i=c_i(A_j-A_i)+(c_j-c_i)A_j+t_j-t_i$; by (a), $|c_j-c_i|\le\frac13(|g_i|+|g_j|+2|g_k|)$ and $|g_m|\le1.001\,\theta^\circ/L_m$; and $|t_j-t_i|\le2\,\bar t$.
(ii) By Proposition~\ref{e:prop:class}(a),(b) and Lemma~\ref{e:lem:X}, for $j=i+1$: $a_i-a_j=A(c_i-c_j)+t_i-t_j=\frac13A(2g_k-g_i-g_j)-\hat e_k$; and $|g_m|\le1.001\,\theta_m/L_m$, $|\hat e_k|\le W_k\theta_k+w_k\theta_k'$.
(iii) $x(1-\frac16x^2)\le\operatorname{arsinh}x\le x$ with $x=\frac12e^{-3T}<0.0142$. (iv) $\mathrm{err}_{mi}\le0.1$ because $A_m/L_n<\frac23\cdot3.43$ for all $m,n$; so $a_m\ge a_i-0.1$ by (i), $b_m\ge2a_m+\rho-\gamma$ gives
$b_m-a_i\ge a^\circ+\rho-0.11$, and $\theta_m'/\theta_i\le e^{-3(1.5\rho-0.67)}(1+\nu)<1.5\cdot10^{-6}$; and $\sum w_m<2$.
\end{proof}

\begin{proposition}\label{e:prop:tests}
Number the types so that $A_1\le A_2\le A_3$ \textup{(}the statements below do not depend on the orientation\textup{)}.
\begin{itemize}
\item[(F)] \emph{First order.} Let $\nu^\circ=4\cdot10^{-5}$. For $j=2,3$ with $A_j>A_1$ let $I_j=(0,\ e^{-3(c^\circ(A_j-A_1)-\mathrm{err}_{j1})}(1+\nu^\circ)]$. For $j$ with $A_j=A_1$ let
$I_j=[e^{-3\epsilon_j}(1-\nu^\circ),\ e^{3\epsilon_j}(1+\nu^\circ)]$, where $\epsilon_j$ is the smaller of $\mathrm{err}_{j1}$ and of the bound $\mathrm{err}^=_{1j}$ of Lemma~\ref{e:lem:ratios}(ii) with
$\theta_k$ replaced by $\theta^\circ\sup I_k$ if $A_k>A_1$ and by $\theta^\circ$ if $A_k=A_1$. Then $\theta_j/\theta_1\in I_j$. So
if for each of the four choices of signs $\sigma_2,\sigma_3=\pm1$ the interval $W_1+\sigma_2W_2I_2+\sigma_3W_3I_3$ does not meet $[-\beta^\circ,\beta^\circ]$, the configuration is impossible.
\item[(S)] \emph{Second order.} Let $A_1=A_2=:A<A_3$, $L_1=L_2=:L$, $A+L\ge A_3$, and $\sigma_1=-\sigma_2$. Put $w=A/L$, $W=1+w$, $K=W_3+\frac{2A}{3L_3}$ and $\psi=e^{-3(c^\circ(A+L-A_3)-\mathrm{err}')}(1+\nu^\circ)$,
$\mathrm{err}'=\frac{1.001\,\theta^\circ}3(A+L)\bigl(\frac1{L_1}+\frac1{L_3}+\frac2{L_2}\bigr)+2\,\bar t$. Then there is a number $\tau$ with $0<\tau\le\theta^\circ$ and
\[ \tau\ \ge\ \frac{(W_3-2w\psi-\beta^\circ)(1-w\theta^\circ)}{3W\,(K+\frac23w\psi+\beta^\circ)} . \]
So if the right side is larger than $\theta^\circ$, the configuration with these signs is impossible.
\end{itemize}
All the quantities in \textup{(F)} and \textup{(S)} are monotone in $\rho$ in the favourable direction, so it is enough to verify the conditions at $\rho=3.5$.
For each of the $44$ configurations of Table~\ref{e:tab}, either \textup{(F)} applies, or \textup{(F)} excludes the signs with $\sigma_1=\sigma_2$ and \textup{(S)} excludes the others.
\end{proposition}
\begin{proof}
(F) Divide \eqref{e:eq:comp} by $\sigma_1\theta_1$ and use Lemma~\ref{e:lem:ratios}; in (ii), $\theta_k\le\theta_1\sup I_k\le\theta^\circ\sup I_k$ if $A_k>A_1$.

(S) Let $s=1$ if $(1,2,3)$ is the cyclic order of the types and $s=-1$ otherwise. By Proposition~\ref{e:prop:class}(a),(b) and Lemma~\ref{e:lem:X},
\[ s\,(a_1-a_2)=s\,A(c_1-c_2)+s\,(t_1-t_2)=\tfrac13A\,(2g_3-g_1-g_2)-\hat e_3 . \]
Here $g_1+g_2=(\eta_1+\eta_2)/L$, $\ \eta_1+\eta_2=\varepsilon_1'+\varepsilon_2'-\sigma_1(\theta_1-\theta_2)$ because $\sigma_2=-\sigma_1$, $\ g_3=(\varepsilon_3'-\varepsilon_3)/L_3$ and $\hat e_3=W_3\varepsilon_3-w_3\varepsilon_3'$. So with $\Delta=a_1-a_2$
\[ s\Delta=-K\varepsilon_3+\tfrac13w\,\sigma_1(\theta_1-\theta_2)+R,\qquad R=\Bigl(\frac{2A}{3L_3}+w_3\Bigr)\varepsilon_3'-\tfrac13w\,(\varepsilon_1'+\varepsilon_2') . \]
By the mean value theorem and (F1), $\theta_1-\theta_2=-3\tau\Delta$ with $\tau=\tanh\theta(\xi)$, $\xi$ between $a_1$ and $a_2$; so $0<\tau\le\theta^\circ$, and
\[ \Delta\,(s+w\sigma_1\tau)=-K\varepsilon_3+R,\qquad |\Delta|\le\frac{K\theta_3+|R|}{1-w\theta^\circ} . \]
On the other hand \eqref{e:eq:comp} reads $-3\sigma_1W\tau\Delta+\sigma_3W_3\theta_3=\beta$, so $3W\tau|\Delta|\ge W_3\theta_3-|\beta|$. Finally $\theta_1',\theta_2'\le\psi\,\theta_3$: as in Lemma~\ref{e:lem:ratios}(i),
$b_1-a_3=c_3(A+L-A_3)+(c_1-c_3)(A+L)+t_1-t_3\ge c^\circ(A+L-A_3)-\mathrm{err}'$, and the same for $b_2$; and $\theta_3'\le1.5\cdot10^{-6}\theta_3$. Hence $|R|\le(\frac23w\psi+2\cdot10^{-6})\theta_3$ and
$|\beta|\le(2w\psi+10^{-6})\theta_3$, and the two inequalities for $|\Delta|$ give the bound for $\tau$.

\emph{Monotonicity.} $c^\circ$ increases with $\rho$, while $\theta^\circ$, $\bar t$ and the $\mathrm{err}$ are bounds valid for all $\rho\ge3.5$; so the intervals $I_j$ for $A_j>A_1$ shrink, those for $A_j=A_1$ do not grow, $\psi$ decreases, and the bound in (S) does not decrease.

\emph{Verification.} The final column of Table~\ref{e:tab} gives the results of \texttt{eight2\_caseC.py}, independently checked with outward rounding by \texttt{signs.py}. Three examples, at $\rho=3.5$. For $(1,1,1;2,2,2)$: $W_i=\frac32$, $\mathrm{err}^=\le2.17\,\theta^\circ$ and $I_2,I_3\subset[0.91,1.10]$; a sum $\frac32(1\pm x\pm y)$ with $x,y\in[0.91,1.10]$ is not $0$.
For $(1,2,2;4,4,4)$: $W=(\frac54,\frac32,\frac32)$, $c^\circ\ge1.72$, $I_2=I_3\subset(0,0.007]$. For $(2,2,3;16,16,8)$: $W_1=W_2=\frac98$, $W_3=\frac{11}8$, $c^\circ\ge0.82$, $I_3\subset(0,0.11]$; the signs $\sigma_1=\sigma_2$ are excluded by (F);
for $\sigma_1=-\sigma_2$, $K=\frac{11}8+\frac16$, $\psi<10^{-15}$, and (S) gives $\tau\ge\frac{11/8}{3\cdot(9/8)\cdot(37/24)}\,(1-0.002)>0.263$, while $\tau\le\theta^\circ<0.0141$.
\end{proof}

\begin{remark}
What the test (S) says: when $A_1=A_2$ and $L_1=L_2$, the two smallest solutions $A_1$, $A_2$ can have $W_1\theta_1-W_2\theta_2$ small, but then $a_1-a_2$ is determined to the first order by the third offset,
$a_1-a_2\approx\mp K\varepsilon_3$ with $K>1$, while \eqref{e:eq:comp} needs $a_1-a_2\approx\pm W_3\varepsilon_3/(3W\theta_1)$, larger by the factor $1/\theta_1$.
\end{remark}

\section{\texorpdfstring{At most five small solutions for $D\ge e^{21}$}{At most five small solutions for large D}}\label{e:sec:proof}

\begin{proposition}\label{e:thm:five}
If $D\ge e^{21}$, then $F(x,y)=1$ has at most five small solutions, and $N_F\le8$.
\end{proposition}
\begin{proof}
Let $\rho\ge3.5$ and suppose there are six small solutions. By (F6) they are two of each type, and Sections~\ref{e:sec:lines}--\ref{e:sec:list} apply: the three lines are concurrent (Proposition~\ref{e:prop:N}); the integer configuration of
Proposition~\ref{e:prop:class} is, after a permutation of the types and division by a common factor \textup{(}which change neither $W_i$, nor the ratios $A_i/L_j$, nor the inequalities with $c$ rescaled\textup{)}, one of the $44$ of Lemma~\ref{e:lem:list}; and each of these is impossible by Proposition~\ref{e:prop:tests}.
So there are at most five small solutions, and by (F6) at most three large ones.
\end{proof}

\section{\texorpdfstring{The range $10^6<D<e^{21}$: a search}{The middle range: a search}}\label{e:sec:search}

\begin{proposition}\label{e:prop:search}
If $10^6<D<e^{21}$, then $F(x,y)=1$ has at most five small solutions.
\end{proposition}

The proof is a computation; this section describes what was computed and why it is complete.

\begin{lemma}\label{e:lem:S1}
Let $D>10^6$, and suppose $F(x,y)=1$ has six small solutions. Then one of them, $P$, has $H(P)\le D$.
\end{lemma}
\begin{proof}
Here $\rho>2.302$. If all six had $H>D$, then $e^{2T}>e^{4\rho}-e^{-4T}>e^{4\rho}-1$ by \eqref{n:eq:H}, so $T>2\rho-10^{-4}$ for all six. Two of them, $P$ and $Q$ with $T_P\le T_Q$, have the same type. By Lemma~\ref{n:lem:same},
$e^\rho\le e^{T_Q-2T_P+\theta_Q}+e^{T_P-2T_Q+\theta_P}$, and the second term is at most $e^{-T_P+\theta_P}\le e^{-2\rho+0.0002}$. So $T_Q-2T_P\ge\rho+\log(1-e^{-3\rho+0.0002})-\theta_Q\ge\rho-0.0012$ and
$T_Q\ge5\rho-0.0014>\Tm$: $Q$ is not small.
\end{proof}

\emph{The forms.} Base $F$ at the solution $P$ of Lemma~\ref{e:lem:S1}: $F\circ M$ with $M\in SL_2(\Z)$ of first column $P$ is monic, and its Hessian at $(1,0)$ is $H(P)$. A substitution $x\mapsto x+ky$ and, if necessary, $y\mapsto-y$ \textup{(}which preserves $D$, $H$ and the number of
small solutions\textup{)} give the form
\[ F=X^3+bX^2Y+cXY^2+dY^3,\qquad b\in\{0,1\},\quad d>0\text{ if }b=0, \]
\[ 10^6<D\le1318815734,\qquad \mathcal P:=b^2-3c\le D, \]
where $\mathcal P=H(1,0)$ \textup{(}the Hessian of $F$ is $\mathcal PX^2+\mathcal QXY+\mathcal RY^2$ with $\mathcal Q=bc-9d$, $\mathcal R=c^2-3bd$, $4\mathcal P\mathcal R-\mathcal Q^2=3D$\textup{)}. There are $21{,}200{,}079$ such triples $(b,c,d)$, of which $455{,}038$ are reducible.
For completeness, put $P=b^2-3c$, $G=2b^3-9bc+27d$ and $U=1318815734$.
Since $0<P\le U$, it suffices to run over $-439605244\le c\le0$.
For fixed $b,c$ the identity $27D=4P^3-G^2$ gives
\[
 \max(0,4P^3-27U)\le G^2\le4P^3-27\max(P,1000001),\qquad
 G\equiv 2b^3-9bc\pmod{27}.
\]
We enumerate both signs with the stated restriction when $b=0$, counting $G=0$ at most once.

\emph{Completeness for one form.} Let $\alpha_1<\alpha_2<\alpha_3$ be the roots of $f(t)=F(t,1)$.
\begin{itemize}
\item[(i)] $|f'(\alpha_i)|=\sqrt D/|\delta_i|\ge1/\sqrt2$, since $\delta_i^2\le\sum_l\delta_l^2=2\mathcal P\le2D$.
\item[(ii)] Let $(x,y)$ be a solution with $y\ne0$ and $\alpha_i$ the root nearest to $x/y$. For $j\ne i$, $|x-\alpha_jy|\ge\frac12|\alpha_i-\alpha_j||y|$, so $|x-\alpha_iy|\le4/(|f'(\alpha_i)|y^2)\le5.66/y^2$. If $|y|\ge12$,
then $|x/y-\alpha_i|<1/(2y^2)$ \textup{(}otherwise $|y|\le8/|f'(\alpha_i)|\le11.32$\textup{)}, and $x/y$ is a convergent of $\alpha_i$ \textup{(}Legendre\textup{)}.
\item[(iii)] A small solution has $y^2\le4\mathcal PH/(3D)\le0.6912\,\mathcal PD$.
\end{itemize}
So it is enough to test $(1,0)$, the pairs with $1\le|y|\le11$ and $|x-y\alpha_l|\le5.66/y^2+\frac12$, and $\pm(p,q)$ for the convergents $p/q$ of the three roots with $q\le\sqrt{0.6912\,\mathcal PD}+2$.

\emph{Arithmetic.} The first program, \texttt{search6.c}, uses quadruple precision to enclose the roots. It accepts a partial quotient when the interval for the complete quotient lies in one cell $[k,k+1)$.
In the case of two adjacent candidate digits at the cut-off it tests the only possible remaining convergent within the denominator bound. It evaluates $F(p,q)$ modulo $2^{128}$ and uses the residue as a signed value only when a size check gives $|F(p,q)|<2^{126}$.
The root and continued-fraction checks flagged $48$ forms, which were treated by the exact program below.

\emph{Checks.} (1) For $D\le10^6$, counting all solutions with $|y|\le10^{10}$, the program finds the maximum number of solutions $9$ for $D=49$, $6$ for $D=81,229,257,361$, and at most $5$ otherwise, as in the table of \cite{B}.
(2) An independent program in exact integer arithmetic \texttt{verify6.py} \textup{(}roots isolated by exact bisection to $2^{-240}$ between rational points next to the critical points of $f$; continued fractions as the common prefix of those of the two
ends of the bracket; brute force for $|y|\le30$\textup{)} gives the same sets of small solutions on $2959$ sampled forms \textup{(}random, and with nearly double roots\textup{)}, on the $103$ forms with many solutions of the first chunk and of check (1), and on $300$ of the $728$ forms with five small solutions.

(3) A second program \texttt{recount4.c}, written independently from the description above \textup{(}the roots are compared with rational points by Descartes' rule applied to the Taylor coefficients there, the continued fractions are
obtained by doubling and bisection on the complete quotients, and all decisions use exact integer comparisons with intermediates of up to $128$ bits\textup{)}, reproduces the counts below and the list of the $728$ forms with five small solutions exactly; it has no
exceptional forms. The integer program covers the full range by itself. It works with the polynomial translated by the floor of the root. It corrects each floating-point square-root seed by integer comparisons before using it.
It records pairs with positive denominator for both signs of the value. A pair with value $-1$ represents its negative.

\emph{Result.} The last range of the first program includes two extra values of $c$ ruled out by $\mathcal P\le D$. \textup{(}The $48$ flagged forms were treated by \texttt{verify6.py}; two of them have five small solutions.\textup{)}
\[ \begin{array}{lrrrr}
c&\text{irreducible forms}&\text{reducible}&\text{flagged}&\max\#\text{small}\\\hline
0\ge c\ge-1000&8{,}818{,}679&53{,}032&0&5\\
-1001\ge c\ge-10^4&8{,}295{,}054&82{,}435&0&5\\
-10^4>c\ge-439{,}605{,}246&3{,}631{,}308&319{,}571&48&5
\end{array} \]
The number of forms with $k$ small solutions, $k=1,\dots,5$: $19{,}802{,}709$; $912{,}206$; $21{,}430$; $7{,}968$; $728$ (total $20{,}745{,}041$). No form has six. The forms with five small solutions have $1{,}048{,}549\le D\le1.32\cdot10^9$.
As a test of Proposition~\ref{e:thm:five}, the same program on the forms with $e^{21}<D\le1.6\cdot10^9$ and $|c|\le3000$ \textup{(}$2{,}197{,}841$ irreducible forms\textup{)} finds at most five small solutions, as it must.
This proves Proposition~\ref{e:prop:search}.
\subsection{Complete solution sets below $e^{21}$}\label{sec:complete}
Let $S_F$ be the number of small solutions. The search finds every form with $S_F\ge4$ and $10^6<D<e^{21}$: two of four small solutions have the same type, and the following lemma shows that the form, based at one of them,
is among the triples of the search.

\begin{lemma}\label{lem:cover}
Let $D>10^6$, and let $P,Q$ be two small solutions of the same type, numbered so that $M_P\le M_Q$, where $s<m<M$ are the absolute values of the $\lambda_l$ as in Section~\ref{n:sec:inv}. Then $H(P)\le D$.
\end{lemma}
\begin{proof}
We have $smM=1$, $M=m+s$ and $H=D^{1/3}(mM+s^2)$. If $H(P)>D$, then $s_P^{-1}+s_P^2>D^{2/3}$, so $s_P<(D^{2/3}-1)^{-1}$. As $Q$ is small, $M_Q\le\sqrt{m_QM_Q}+s_Q\le0.72D^{5/6}+1$; and $s_QM_P\le s_QM_Q=1/m_Q\le2^{1/3}$,
because $1=s_Qm_QM_Q\le2m_Q^3$. By Lemma~\ref{n:lem:same} \textup{(}in the form $D^{1/6}\le s_PM_Q+s_QM_P$ of its proof\textup{)},
$D^{1/6}\le(0.72D^{5/6}+1)/(D^{2/3}-1)+2^{1/3}$, which is false for $D>10^6$.
\end{proof}

The forms with $S_F=4$ and with $S_F=5$ found by the search are $7{,}968$ and $728$ normalised triples, in $2{,}038$ and $182$ equivalence classes; the equivalences were checked by explicit integral substitutions of
determinant $\pm1$. Distinct classes have distinct discriminants, except at $D=2{,}539{,}129$, where $X^3+X^2Y-92XY^2-181Y^3$ and $X^3+X^2Y-262XY^2+1519Y^3$ are inequivalent: the cubic polynomials have no root, respectively
three roots, modulo $19$. For one representative of each of the $2{,}220$ classes the complete set of solutions was computed with the Thue solver of PARI/GP \cite{PARI}, \texttt{thue(thueinit(}$F(X,1)$\texttt{,1),1)}, where the flag in
\texttt{thueinit} asks for a result which does not depend on the Generalised Riemann Hypothesis; the solver uses the method of Bilu and Hanrot \cite{BiH}. The solutions were checked by substitution and transported to all
$8{,}696$ normalised forms; in every case the complete set is the set of small solutions found by the search. As a control, the same computation for Bennett's representatives of discriminants $49,81,229,257,361$ gives
$9,6,6,6,6$ solutions.

\begin{proposition}\label{prop:complete}
Let $10^6<D<e^{21}$. If $F(x,y)=1$ has at least four small solutions, then it has no large solution, and $N_F\in\{4,5\}$. Consequently $N_F\le6$.
\end{proposition}
\begin{proof}
The first statement is the computation. If there are at most three small solutions, there are at most three large ones by Proposition~\ref{n:prop:B}.
\end{proof}

\begin{corollary}\label{cor:six}
Let $F$ be an irreducible binary cubic form with $0<D<e^{21}$, not equivalent to $X^3+X^2Y-2XY^2-Y^3$. Then $N_F\le6$; and $N_F=6$ is possible for $D>10^6$ only with three small and three large solutions.
\end{corollary}
\begin{proof}
For $D\le10^6$ this is the table of \cite[Section~9]{B}, and for $10^6<D<e^{21}$ Proposition~\ref{prop:complete}.
\end{proof}

Unlike Theorem~\ref{thm:eight}, Corollary~\ref{cor:six} depends on the correctness of a general-purpose Thue solver for $2{,}220$ equations.

\subsection{\texorpdfstring{Proof of Theorem~\ref{thm:eight}}{Proof of Theorem 2}}\label{sec:proof:eight}
For $D\le10^6$ the statement is the table of \cite[Section~9]{B}: there $N_F\le9$, with equality only for the class of discriminant $49$, $N_F=6$ only for $D=81,229,257,361$, and $N_F\le5$ otherwise. For $10^6<D<e^{21}$ there
are at most five small solutions by Proposition~\ref{e:prop:search}, and for $D\ge e^{21}$ by Proposition~\ref{e:thm:five}; in both cases $\Delta=3D\ge72000$, so there are at most three large solutions by
Proposition~\ref{n:prop:B}, and $N_F\le8$. \qed

\section{Forms with five solutions}\label{sec:ex}

\subsection{A family}
For $n\ge2$ let
\[ F_n=(X+nY)(X+(n+1)Y)(X-2nY)-Y^3=X^3+X^2Y-(3n^2+n)XY^2-(2n^3+2n^2+1)Y^3 . \]
Its discriminant is $81n^4-54n^3-45n^2+18n-23>0$, and it has the five different solutions
\[ (1,0),\quad(n,-1),\quad(n+1,-1),\quad(-2n,-1),\quad(3n^2-n+1,\ 1-3n), \]
as one checks by substitution. It is irreducible: an integer root $t$ of $F_n(t,1)$ would make $(t+n)(t+n+1)(t-2n)=1$, so the consecutive integers $t+n$ and $t+n+1$ would both be units. The substitution
$(X,Y)\mapsto(X+nY,-Y)$ takes $F_n$ to $X(X-Y)(X+3nY)+Y^3$, the member $t=-3n$ of the first family $X^3-(t+1)X^2Y+tXY^2+Y^3$ of \cite{BG}. With Theorem~\ref{thm:abc} this proves that
$N_{F_n}=5$ for all large $n$. \textup{(}For $n=-1$ the form is the form of discriminant $49$.\textup{)}

\subsection{The search}
Bennett and Ghadermarzi \cite{BG} solved all equations with $0<D\le10^7$; the forms with at least five solutions are those of three families,
\[ X^3-(t+1)X^2Y+tXY^2+Y^3,\qquad X^3-t^2XY^2+Y^3,\qquad X^3-(t^4-t)X^2Y+(t^5-2t^2)XY^2+Y^3, \]
and finitely many exceptional classes. The search of Section~\ref{e:sec:search} found $728$ normalised forms with five small solutions, in $182$ equivalence classes. $180$ of them are exactly the members of the three
families with $10^6<D\le e^{21}$ \textup{(}$159$, $19$ and $2$ classes\textup{)}; this is also a test of the completeness of the search. The other two are: the exceptional class of \cite{BG} with $D=1{,}257{,}849$, represented by
$X^3+18X^2Y-21XY^2-37Y^3$, with the solutions $(1,0)$, $(-19,1)$, $(-1,1)$, $(2,1)$ and $(-4903,4996)$; and a class with $D=743{,}043{,}109$, beyond the range of \cite{BG}, represented by $X(X-116Y)(X-118Y)+Y^3$, with the solutions
\[ (1,0),\qquad(0,1),\qquad(116,1),\qquad(118,1),\qquad(200621218,\,1700241). \]
It is not in the three families. By the computation of Section~\ref{sec:complete}, in both classes the five solutions listed are all the solutions.

\subsection{Split forms}
The forms $\prod_{i=1}^3(X-r_iY)+Y^3$ with distinct integers $r_i$ have the four solutions $(1,0)$, $(r_i,1)$. Up to translation they are the forms $X(X-aY)(X-bY)+Y^3$, $0<a<b$.
Among the $2{,}025{,}446$ of them with $10^6<D\le5\cdot10^{17}$, every one has four or five small solutions; $53{,}834$ have five, and all of these except two are in the three families above. The two exceptions
are the two forms just described; the first one is equivalent to $X(X-18Y)(X-21Y)+Y^3$, whose fifth solution is $(90021,4996)$.
An independent check uses $d=b-a$ and the identity
\[
 D=a^2d^2(a+d)^2-2(a-d)(a+2d)(2a+d)-27 .
\]
With $n=\min(a,d)$, $m=\max(a,d)$, we have $D\ge n^2m^4/2-27$ if $m\ge36$.
It suffices to take $n\le1000$, $m\le31623$, testing both orders if $m>n$.
Each form is irreducible since three distinct integers cannot have product $-1$.
For all retained forms $H(1,0)=a^2+ad+d^2\le D$ was checked, so the continued fraction test of Section~\ref{e:sec:search} applies.
With exact integer arithmetic, $1{,}971{,}612$ forms have four small solutions.
Of those with five, $53{,}118$, $700$ and $14$ match the respective families by translating the roots of the split product.
Indeed the root sets before translation are $\{0,1,t\}$, $\{0,-t,t\}$ and $\{0,t,t^4-2t\}$.
The remaining pairs $(a,b)$ are $(18,21)$ and $(116,118)$, and the two corresponding classes are outside the families by discriminant.

\subsection{Small and large solutions in some forms}\label{n:sec:ex}

The table gives, for some forms, the solutions found, by type, with $T/\rho$; \emph{t} marks the tiny solution and \emph{L} a large one \textup{(}script \texttt{nine\_families.py}\textup{)}.
\begin{center}\small
\begin{tabular}{llll}
\toprule
form & $D$ & $\rho$ & $T/\rho$ by type\\
\midrule
$X^3-X^2Y-2XY^2+Y^3$ & $49$ & $0.65$ & $(0.26,\,1.34,\,3.67)$ three times\\
$X^3-4XY^2+Y^3$ & $229$ & $0.91$ & $(0.24^{\,t},\,1.43)$; $(0.49,\,2.01)$; $(1.11,\,7.24^{\,L})$\\
$X^3-1001X^2Y+1000XY^2+Y^3$ & $1.0\cdot10^{12}$ & $4.61$ & $(0.500,\,2.000)$; $(0.500)$; $(0.500,\,2.000)$\\
$X^3-200^2X^2Y+Y^3$ & $2.6\cdot10^{14}$ & $5.53$ & $(0.021^{\,t},\,1.042)$; $(1.042)$; $(0.916,\,2.833)$\\
$X^3+100X^2Y-2XY^2-100Y^3$ & $4.0\cdot10^{8}$ & $3.30$ & $(0.395^{\,t},\,3.185)$; $(0.602)$; $(0.608)$\\
$X^3-1000XY^2+Y^3$ & $4.0\cdot10^{9}$ & $3.68$ & $(0.031^{\,t})$; $(0.875,\,2.749)$; ---\\
\bottomrule
\end{tabular}
\end{center}
In the fourth and the sixth form the tiny solution is near the turning point of a branch, $T_0\approx\frac16\log2$; the type which has two further solutions is the opposite one \textup{(}the largest
$|\lambda_l(P_0)|$\textup{)}, their units are $\varepsilon,\varepsilon^3$ relative to $P_0$, and $T/\rho\to1,3$. Proposition~\ref{n:thm:tiny} says that this cannot happen on the type of $P_0$ itself.
In the form of discriminant $229$ the bound $T\le5\rho$ for small solutions is visible: the sixth solution $(508,273)$ is large.
\section{Remarks}\label{sec:rem}

\subsection*{\texorpdfstring{Seven, six and five without $abc$}{Seven, six and five without abc}}
For $0<D<e^{21}$ the bound is six apart from the exceptional class of discriminant $49$ \textup{(}Corollary~\ref{cor:six}\textup{)}. In the range $10^6<D<e^{21}$ six solutions would mean three small and three large ones. For $D\ge e^{21}$, with Bennett's bound for the large solutions, eight solutions mean: a large solution of each type, two small solutions in two of the types and one in the third. To exclude this one has to control a
large solution, at the end of an exponential gap; this is what linear forms in logarithms do in \cite{O,A}, for $D>1.4\cdot10^{57}$. Theorem~\ref{thm:huge} gives an explicit superpolynomial lower bound on the sixth Hessian; we do not know how to exclude it without (ABC).

\subsection*{\texorpdfstring{Where the constant $e^{21}$ comes from}{Where the constant comes from}}
The threshold corresponds to $\rho=3.5$. Above $\rho=5$ the two inequalities in Section~\ref{e:sec:N} suffice.
In the remaining interval the computation first forces $k_1=k_2=1$ and the congruence argument in Lemma~\ref{e:lem:k1enum} rules out the remaining cases.
Since the finite search covers $D<e^{21}$, we have not tried to optimise this threshold.

\subsection*{The asymptotic and the explicit argument}
Sections~\ref{sec:abc} and~\ref{e:sec:not}--\ref{e:sec:list} follow the same plan. The explicit version has to deal with what the limit hides: the two lines of non-concurrence \textup{(}which disappear in the limit by the
bounded denominators\textup{)}, the integer configurations \textup{(}which in the limit are the rational numbers $x_i,y_i$\textup{)}, and the margins of the window $T\le5\rho-0.3285$.

\section{Computations}\label{sec:comp}

The following computations are used in the proofs. The programs and their outputs are available as ancillary files with the arXiv version of this paper. Theorem~\ref{thm:eight} does not use the PARI/GP computation of Section~\ref{sec:complete}.
\begin{itemize}
\item Section~\ref{sec:quant}: \texttt{verify\_uniform.py} and \texttt{verify\_signs.py} supplement the proof with rational checks of estimates and symbolic checks of signs.
\item Section~\ref{n:sec:pade}: the reciprocal identity in Proposition~\ref{n:prop:B} is proved for all $r\ge1$. The program \texttt{section6\_check.py} verifies it for $1\le r\le24$ and checks the finite numerical comparisons by exact arithmetic. The program \texttt{diagonal6.py} checks the integral pairs and B\'ezout identities, including the correction on p.~1524 of \cite{B}.
\item Section~\ref{e:sec:N}: two grid computations, for $5\le\rho\le8$ and $3.5\le\rho\le5$, of the inequalities (N1), (N2), with the left sides bounded above and the right sides bounded below on each cell by monotonicity.
\item Lemma~\ref{e:lem:k1enum}: an enumeration of $273{,}580$ quadruples with $n_1\ne n_2$ in the enlarged box $1\le n_1,n_2\le140$.
\item Lemma~\ref{e:lem:list} and Proposition~\ref{e:prop:tests}: an enumeration of integer configurations, with a brute-force check of the list, and the tests (F) and (S).
\item Section~\ref{e:sec:search}: the search over $21{,}200{,}079$ forms, in two independent implementations, and the exact verification of $48$ forms.
\item Section~\ref{sec:complete} \textup{(}for Proposition~\ref{prop:complete}, Corollary~\ref{cor:six} and the examples\textup{)}: $2{,}225$ calls of the Thue solver of PARI/GP~2.13.3, and the transport of the solutions to the $8{,}696$ normalised forms by explicit substitutions; the small
solutions of the $7{,}968$ forms with four of them were also recomputed by the first search program.
\end{itemize}
The identities of Sections~\ref{e:sec:lines}--\ref{e:sec:C} were also tested on random configurations, and the inequalities of Sections~\ref{n:sec:lemmas}--\ref{n:sec:six} on random admissible parameters. The split search in Section~\ref{sec:ex} was also checked with \texttt{split.c} and \texttt{split\_families.py}. The computations for Sections~\ref{e:sec:N}--\ref{e:sec:list} were repeated by independently written programs, with outward rounding on the grids; they confirm the bounds stated there, the $277{,}358$ quadruples in the enlarged box of Lemma~\ref{e:lem:k1enum} \textup{(}of which $273{,}580$ have $n_1\ne n_2$\textup{)}, the $44$ configurations of Lemma~\ref{e:lem:list} and the results of the tests.

\end{document}